\documentclass[11pt,letterpaper]{article}
\usepackage[T1]{fontenc}
\usepackage{lmodern,microtype,mathtools,amssymb,amsthm}
\usepackage[letterpaper,textwidth=6.18in,textheight=8.95in,centering,headheight=13pt,headsep=15pt]{geometry}
\usepackage[hidelinks,pdfauthor={},pdftitle={Critical-point holes in stationary Gaussian fields}]{hyperref}
\usepackage{float,subfig}
\usepackage{xcolor}

\usepackage{titling}

\thanksmarkseries{arabic}

\newtheorem{theorem}{Theorem}[section]
\newtheorem{lemma}[theorem]{Lemma}
\newtheorem{proposition}[theorem]{Proposition}
\newtheorem{corollary}[theorem]{Corollary}
\theoremstyle{definition}
\newtheorem{definition}[theorem]{Definition}
\newtheorem{example}[theorem]{Example}
\theoremstyle{remark}
\newtheorem{remark}[theorem]{Remark}
\newcommand{\R}{\mathbb R}
\newcommand{\C}{\mathbb C}
\newcommand{\Z}{\mathbb Z}
\newcommand{\E}{\mathbb E}
\newcommand{\PP}{\mathbb P}
\newcommand{\HH}{\mathcal H}
\newcommand{\LL}{\mathcal L}
\newcommand{\cC}{\mathcal C}
\newcommand{\cB}{\mathcal B}
\newcommand{\cE}{\mathcal E}
\newcommand{\one}{\mathbf 1}
\newcommand{\herm}{\natural}
\DeclareMathOperator{\supp}{supp}
\DeclareMathOperator{\dist}{dist}
\DeclareMathOperator{\spanop}{span}

\DeclareMathOperator{\re}{Re}
\newcommand{\dd}{\,\mathrm d}
\numberwithin{equation}{section}

\newcommand\blfootnote[1]{%
  \begingroup
  \renewcommand\thefootnote{}\footnote{#1}%
  \addtocounter{footnote}{-1}%
  \endgroup
}

\title{Critical point holes in smooth Gaussian fields}
\author{Akshay Hegde \thanks{Email: akshay.hegde@nus.edu.sg \hfill Date: December 2026} \\ { \small Department of Mathematics, National Univeristy of Singapore}}
\date{}
\begin{document}

\maketitle

\begin{abstract}

Let $p_R$ be the probability that a smooth stationary Gaussian field $f$ on $\R^d, d \geq 2,$ has no critical points
in a ball of radius $R$. We estimate $p_R$ in terms of the spectral measure $\mu$ of the field $f$. 
We give a general upper bound for $p_R$ from the local mass of $\mu$. For compactly supported Ahlfors 
regular spectral measures and for spectral measures with density at origin, we determine the hole exponents,
up to  polylogarithmic factors. In particular, we show that $- \log p_R = R^{d+o(1)}$ for short-range fields 
(includes Bargmann--Fock field), while $- \log p_R= R^{d-1+o(1)}$ for $d-$dimensional Berry's random waves.
For compact spectrum with singular density $|\xi|^{-\beta}$, with $0 \leq \beta<d$, at the origin, 
we have $- \log p_R= R^{\mathfrak{h} +o(1)}$ where $\mathfrak{h}= \min \{d, d+2- \beta\}$. 

\end{abstract}


\section{Introduction}\label{sec:intro}

Consider a centered stationary Gaussian field $f :\R^d \to \R$, $d\ge2$, 
with almost surely $C^\infty$-smooth sample paths. Let $\PP$ be the probability measure
and $\E$ be the expectation associated to it. 
Denote the covariance kernel of $f$ by, for $x,y \in \R^d$,
\[K(x-y):= \E[f(x)f(y)].\]
By Bochner's theorem, there exists a unique symmetric, finite, positive Borel measure $\mu$, called the spectral measure of the field $f$,
given by, in our Fourier convention,
\[
 K(x)=\int_{\R^d} e^{ix\cdot\xi}\dd\mu(\xi).
\]

Write $B(x,r)$ for the open
Euclidean ball of radius $r$ centered at $x$, and $B_R=B(0,R)$. We study
\[
 p_R:=\PP\{\nabla f(x)\ne0\text{ for every }x\in B_R\},
 \qquad I_R=-\log p_R .
\]
Thus $p_R$ is the probability of a hole in the critical point set, and $I_R$
is its logarithmic cost. We allow $I_R=+\infty$ when $p_R=0$. The hole
exponent is $\mathfrak{h}$ if $\log I_R/\log R\to\mathfrak{h}$ as $R\to\infty$,
which we write as $I_R=R^{\mathfrak{h}+o(1)}$.

Our motivation to examine $p_R$ is the difference in the
large-scale behavior of two planar fields: Berry's random plane wave 
(spectral measure is arclength measure on the unit circle $S^1$) and 
the short-range real Bargmann--Fock
field (Gaussian spectral density). See Beliaev's survey \cite{Beliaev} for more 
on the background and motivation of these two fields.
One instance in the difference is the large scale spatial fluctuations of their
critical points. Fix a height $u$ outside a finite exceptional set and
count the critical points above $u$. Gass, Peccati and Stecconi showed
that the centered and rescaled counting measure converges to white noise
for the Bargmann--Fock field and to the fractional Gaussian field with the Riesz
covariance kernel $|x-y|^{-1}$ for
the plane wave. In a disc $B_R$ of radius $R$, the count has
variance of order $R^2$ for the Bargmann--Fock field and $R^3$ for the
plane wave \cite{GPS,CMW}. Here we ask how likely it
is that $B_R$ contains no critical point at any height. Writing $p_R$
for this probability, we prove that, as $R\to\infty$,
\[
 p_R =
 \begin{cases}
   \exp\!\big(-R^{1+o(1)}\big) & \text{for the random plane wave},\\
   \exp\!\big(-R^{2+o(1)}\big) & \text{for the real Bargmann--Fock field}.
 \end{cases}
\]

In one dimension, a critical-point hole is the event that the derivative
keeps a strict sign throughout an interval. This is a form of the
Gaussian persistence problem studied by Newell and Rosenblatt \cite{NR}.
For a smooth stationary process with a nonzero absolutely continuous
spectral component, the probability of a critical-point hole on $[0,L]$
is at most $e^{-cL\log L}$ \cite[Proposition~3]{FFN}. The role of low
frequencies is explicit for scalar persistence. Let $q_L$ be the
probability that a smooth centered stationary Gaussian process stays
positive on $[0,L]$. If its spectral density is comparable to
$|\xi|^{-\beta}$ near zero for $0<\beta<1$, then
$-\log q_L\asymp L^{1-\beta}\log L$. If the density is bounded above
and below by positive constants near zero, then $-\log q_L\asymp L$
\cite[Theorem~1.1]{FFN}. In dimension $d$, Feldheim, Feldheim
and Muirhead showed that a density comparable to $|\xi|^{-\beta}$ near
zero, $0<\beta<d$, gives a persistence cost of $R^{d-\beta+o(1)}$ on
$B_R$, with exact logarithmic asymptotics under further regularity
assumptions \cite{FFM}. The effect of a spectral gap on critical-point
holes depends on the dimension. On the line, a gap about zero gives the
upper bound $e^{-cL^2}$ for the hole probability \cite{FFJNN}. The
plane wave has a gap about zero as well, since its spectrum is
supported on the unit circle, yet its hole probability is at least
$e^{-CR\log R}$.

For the random plane wave there is also a direct connection with concentration
of the number of nodal components. Nazarov and Sodin proved concentration
for the nodal count of random spherical harmonics \cite{NS}, and Lakshmi
Priya established the corresponding result for the plane wave
\cite{Priya}. A closed nodal curve contained in $B_R$ encloses a local
extremum. A critical-point hole therefore forces the number of such
curves to be zero, and Priya's concentration estimate gives
$p_R\le e^{-cR}$.

The critical points themselves form a stationary point process in each
of the two planar models, so $p_R$ is also a hole probability in the
usual point-process sense. A homogeneous planar Poisson
process of intensity $\lambda$ leaves $B_R$ empty with probability
$e^{-\lambda\pi R^2}$. Its logarithmic cost is exactly proportional to
area, giving the same hole exponent as the short-range Bargmann--Fock
field. For the zeros of the planar Gaussian analytic function and for
the Ginibre process, the logarithmic cost of an empty disc is of order
$R^4$ \cite{Nishry,Shirai,GN,HKPV}.

\subsection{Main results}

Throughout, the letters $c,C$ denote positive constants independent of parameter $R$, which may change from line to line. 
The notation $X\asymp Y$
means $cY\le X\le CY$ for some constants $c,C>0$. Also, $\supp \mu$ denotes the support of the measure $\mu$. 
Our Fourier convention is $\widehat{\varphi}(\xi)= \int_{\R^d} e^{i \xi \cdot x} \varphi(x) \dd x$. 
We use the multi-index notation with power index denoted by $\alpha$. 

\subsubsection{A general upper bound}

Put $k=\lfloor d/2\rfloor+1$. The bound uses the largest mass of a
frequency ball of radius $1/R$ for a weighted gradient spectrum,
\begin{equation}\label{eq:mass}
 \nu(\dd\xi)=|\xi|^2(1+|\xi|^2)^k\mu(\dd\xi),
 \qquad m_R=\sup_{\eta\in\R^d}\nu\big(B(\eta,R^{-1})\big).
\end{equation}

\begin{theorem}[Local spectral mass]\label{th:upper}
Let $f$ be a $C^\infty$-smooth stationary Gaussian field with spectral measure $\mu$. Suppose that $\supp\mu$ spans $\R^d$. Then there are constants $c>0$ and
$R_0<\infty$, depending only on $d$ and on the law of $f$, such that
\begin{equation}\label{eq:upper}
  p_R\le\exp\big(-c/m_R\big),\qquad\text{that is,}\qquad I_R\ge \frac{c}{m_R},
  \qquad\text{for all }R\ge R_0 .
\end{equation}
\end{theorem}

\subsubsection{Hole exponents for two spectral classes}\label{sec:intro-ahlfors}

\begin{definition}\label{def:ahlfors}
Let $s>0$. A finite Borel measure $\mu$ with support $E$ is
\emph{$s$-Ahlfors regular} if there are constants $c,C,r_0>0$ such that
\begin{equation}\label{eq:ahlfors}
 c\,r^s\le\mu(B(\xi,r))\le C\,r^s
 \qquad(\xi\in E,\ 0<r\le r_0).
\end{equation}
\end{definition}

\begin{theorem}[Ahlfors regular spectra]\label{thm:ahlfors}
Let $\mu$ be symmetric and $s$-Ahlfors regular, with compact support $E$
that spans $\R^d$. Assume that one of the following conditions holds.
\begin{itemize}
\item[\textup{(A)}] The origin belongs to $E$.
\item[\textup{(B)}] There are constants $a_0,b_0>0$ such that for every sufficiently
small $r>0$ there exist $\xi,\eta\in E$ with
\begin{equation}\label{eq:transverse-pair}
 |\xi|\ge a_0,\qquad |\xi-\eta|\le r,\qquad
 \dist(\eta,\R\xi)\ge b_0r .
\end{equation}
\end{itemize}
Then $I_R=R^{s+o(1)}$. More precisely, for all sufficiently large $R$,
\[
 cR^s\le I_R\le CR^s(\log R)^{d+1}.
\]
Condition \textup{(B)} holds whenever $s>1$ or $E$ lies on a sphere of
positive radius centered at the origin. The upper bound improves to
$CR^s\log R$ if $s=d$, or if $s=d-1$ and $E\subset S^{d-1}$.
\end{theorem}

\begin{theorem}[Spectral density at the origin]\label{thm:origin}
Let $\mu(\dd\xi)=w(\xi)\dd\xi$ where $w$ is the spectral density. Assume that 
corresponding field $f$ is $C^{\infty}$-smooth a.s.
Suppose that for some $0\le\beta<d$,
$r_0>0$ and $0<c_0\le C_0<\infty$, the symmetric density $w$ satisfies
\[
 c_0|\xi|^{-\beta}\le w(\xi)\le C_0|\xi|^{-\beta}
 \qquad\text{for almost every }\xi\text{ with }0<|\xi|<r_0 .
\]
Assume also that $|\xi|^2(1+|\xi|^2)^k w(\xi)$ is essentially bounded
on $\{|\xi|\ge r_0\}$.
Then the hole exponent is
\[
 \mathfrak{h}=\min\{d,d+2-\beta\},\qquad I_R=R^{\mathfrak{h}+o(1)} .
\]
For all sufficiently large $R$, $I_R\ge cR^\mathfrak{h}$. When $\beta=2<d$,
$I_R\asymp R^d$. When $2<\beta<d$, $I_R\le CR^\mathfrak{h}\log R$.
For $\beta<2$, the upper bound is $CR^d\log R$ if $\mu$ has compact
support, and $CR^d(\log R)^{1+d/2}$ if
$\int e^{b|\xi|^2}\dd\mu(\xi)<\infty$ for some $b>0$.
\end{theorem}

\subsubsection{Applications}\label{sec:applications}

\begin{example}[The random plane wave]\label{ex:rpw}
In two dimensions, the random plane wave at unit wavenumber has covariance
$K(x)=J_0(|x|)$, where $J_0$ is the Bessel function of the first kind of
order zero. Its spectrum is normalized arc length on $S^1$, the unit circle. 
A ball of radius $r<1$ centered on the circle has mass
$2\arcsin(r/2)/\pi\asymp r$, so the Ahlfors dimension is one. The sphere
clause of Theorem~\ref{thm:ahlfors} gives
\[
 cR\le I_R\le CR\log R,\qquad p_R=\exp\big(-R^{1+o(1)}\big).
\]
\end{example}

\begin{example}[Berry's monochromatic wave in $d$-dimensions]
In dimension $d\ge2$, the unit-wavenumber Berry wave has covariance
$K(x)=\int_{S^{d-1}}e^{ix\cdot\theta}\dd\sigma(\theta)$ for normalized
surface measure $\sigma$. Since the unit sphere $S^{d-1}$ has dimension $d-1$,
taking $s=d-1$ in Theorem~\ref{thm:ahlfors} gives
\[
 cR^{d-1}\le I_R\le CR^{d-1}\log R.
\]

\end{example}

\begin{example}[Uniform density on an annulus]
Fix $0<a<b$ and give $\{a\le|\xi|\le b\}$ normalized Lebesgue measure.
For small $r$, every ball of radius $r$ centered on the annulus contains
a ball of radius $r/4$ lying in the annulus, even at either boundary.
Its spectral mass is therefore comparable to $r^d$. The spectrum is
$d$-Ahlfors regular, and $d>1$ supplies condition \textup{(B)} despite
the gap at the origin. Theorem~\ref{thm:ahlfors} gives
$cR^d\le I_R\le CR^d\log R$.

This example illustrates that we can have (almost) volume-order exponential hole probability
in the spectral gap case for $d>1$. For $d=1$, spectral gap at origin forces a hole upper bound 
of $\exp(-cL^2)$ on a large interval $[0,L]$. Also compare this result with Berry's monochromatic wave in 
$d$-dimensons. 

\end{example}

\begin{example}[The real Bargmann--Fock field]\label{ex:bf}
The covariance $K(x)=e^{-|x|^2/2}$ corresponds to the density
$w(\xi)=(2\pi)^{-d/2}e^{-|\xi|^2/2}$. This density is comparable to one
near zero, its weighted density in \eqref{eq:mass} is bounded, and
$\int e^{b|\xi|^2}\dd\mu(\xi)<\infty$ for $0<b<1/2$. Thus
Theorem~\ref{thm:origin} with $\beta=0$ gives exponent $d$, with
\[
 cR^d\le I_R\le CR^d(\log R)^{1+d/2}.
\]
\end{example}

\begin{example}[A power-law singularity]
Consider $w(\xi)=|\xi|^{-\beta}\one_{\{|\xi|<1\}}$, $0\le\beta<d$, so it is a compactly supported
density with singularity at the origin. We need the condition $0 \leq \beta <d$ so that the spectral measure
$\mu$ is finite measure. For each dimension $d\geq 2$, by Theorem \ref{thm:origin}, we have $I_R= R^{d+o(1)}$ for each $0 \leq \beta <2$. 
The reason is, the spectral density of the gradient field contributes the factor $|\xi|^2$ in \eqref{eq:mass}, flattening the singularity at the origin. 
So we can no longer use the low frequency waves to create critical point holes. 

$\beta=2<d$ is the only case where we are able to compute $I_R$ up to  constant factors, as opposed to polylogarithmic factors in other cases.
Note that $|\xi|^{-2}\one_{\{|\xi|<1\}}$ can be thought of as the spectral density of ultraviolet cutoff of the Gaussian free field (GFF). 
The mechanism is the following: for a density comparable to $|\xi|^{-\beta}$ near zero, frequencies below $1/R$ contribute to the
variance of the directional derivative $\partial_u f$ an amount
\[
 \int_{B(0,1/R)} (u\cdot\xi)^2 w(\xi)\dd\xi
 \asymp \int_0^{1/R} r^{d+1-\beta}\dd r
 \asymp R^{-(d+2-\beta)},\qquad |u|=1 .
\]
A ball of the same radius in a region where the weighted density is
bounded above and below by positive constants has mass of order $R^{-d}$.
The two scales agree at $\beta=2$.
\end{example}

\paragraph{Further cases with volume exponent:} In the plane, a radial density can be more singular than every
integrable power law at zero and still have hole exponent two.

\begin{proposition}[Planar radially monotone spectra]\label{prop:planar}
Let $d=2$ and suppose that $\mu$ has density $w(|\xi|)$, where
$w:(0,\infty)\to[0,\infty)$ is nonincreasing, vanishes outside a bounded
interval, is not identically zero, and satisfies
$\int_0^\infty w(r)\,r\dd r<\infty$. Then $cR^2\le I_R\le CR^2\log R$ for
all sufficiently large $R$.
\end{proposition}

For example, take
$w(r)=r^{-2}(\log(e/r))^{-2}\one_{\{0<r<1/2\}}$.
The integral $\int_0^{1/2}w(r)r\dd r$ is finite after the substitution
$u=\log(e/r)$. Proposition~\ref{prop:planar} gives $I_R=R^{2+o(1)}$,
even though $r^\beta w(r)\to\infty$ as $r \to 0$ for every $\beta<2$.

In any dimension $d\ge2$, integrability of the covariance gives the
volume exponent even if the spectral density vanishes near the origin.

\begin{proposition}[Integrable covariance]\label{prop:short-range}
Let $K\in L^1(\R^d)$ be the covariance of a nonzero smooth stationary
Gaussian field. Then $I_R=R^{d+o(1)}$. If the spectral density $w$ also
satisfies $\sup_\xi (1+|\xi|^2)^{k+1}w(\xi)<\infty$, then
$I_R\ge cR^d$ for all sufficiently large $R$.
\end{proposition}

\subsection{Discussion}

\begin{remark}[On the spanning hypothesis]\label{rem:span}
If $V=\spanop(\supp\mu)$ is a proper subspace and $P_V$ denotes orthogonal
projection, then $\E|f(x)-f(P_Vx)|^2=0$ for each $x$. By continuity,
$f=f\circ P_V$ almost surely, and a critical-point hole in $B_R$ is a
hole for $f|_V$ in $V\cap B_R$. 

Even for a spanning spectrum, large holes can have probability zero.
For instance, take $f(x)=\sum_{j=1}^d(A_j\cos x_j+B_j\sin x_j)$ with
independent standard normal coefficients. Each $\partial_j f$ has a zero
at some $|x_j|\le\pi/2$, so $p_R=0$ for $R>\pi\sqrt d/2$. Here $\mu$ has
atoms and $m_R$ stays bounded below.
\end{remark}

\textbf{Further questions:} An immediate question is, what are the sharp asymptotics of $-\log p_R$ 
for the random plane wave and the planar Bargmann--Fock field? 
Our bounds determine the power of $R$ in each case but leave open whether logarithmic corrections occur.
Can the leading constant be expressed in terms of a spectral quantity associated
with the field, as in the persistence asymptotics of Feldheim, Feldheim
and Muirhead \cite{FFM}?

Next question is regarding the geometry of the conditioned field. 
Conditioned on having no critical point in $B_R$, does the field admit
a limiting profile after rescaling, analogous to the equilibrium
potential for the discrete Gaussian free field conditioned to remain
positive \cite{FFM, BDZ}? From the point process perspective, for the planar Gaussian analytic function, the
limiting density of zeros vanishes in an annulus surrounding a large
hole \cite{GN}. What is the limiting density of the critical points conditioned 
on the hole event, say for random plane wave model? 

\section{Proof strategy}\label{sec:method}

\subsection{Upper bound}

Place $N\asymp R^d$ balls of a fixed radius $\rho$ in $B_R$, with their
centers far enough apart that the doubled balls are disjoint.
A ball $D$ with center $z$ contains a local maximum if
$f(z)>\max_{\partial D} f$. Give it the score
\[
 S_D(f)=\min\{1,[f(z)-\max_{\partial D} f]_+\},
 \qquad F_R(f)=\frac1N\sum_D S_D(f).
\]
On a critical-point hole every score vanishes. We show, by stationarity $\E F_R=s_0>0$ independently of $R$.
Now, shifting $f$ by $h$ changes $S_D$ by at most $\rho\sup_D|\nabla h|$. A local
Sobolev inequality bounds the sum of these squared suprema by the
integral over the doubled balls of the squared derivatives of $h$ up
to order $k+1$, starting with the gradient. For $h$ in the
Cameron--Martin space $\HH$, the restriction estimate
(Lemma~\ref{lem:rest}) bounds that integral by $CR^dm_R\|h\|_{\HH}^2$.
Cauchy--Schwarz and $N\asymp R^d$ now give
\[
 |F_R(f+h)-F_R(f)|\le C\sqrt{m_R}\,\|h\|_{\HH}.
\]
Gaussian concentration for this Lipschitz functional gives
$p_R\le\PP\{F_R(f)=0\}\le\exp(-c s_0^2/m_R)$.
Section~\ref{sec:master} carries out the argument.

This use of Gaussian concentration follows Nazarov and Sodin's work on
random spherical harmonics. Outside a rare exceptional set, they bounded
the loss of nodal components under small perturbations and then applied
Gaussian isoperimetry \cite{NS}.
Lakshmi Priya adapted the argument to the random plane wave. Her
restriction estimate uses the largest spectral mass of an arc of length
$1/R$, comparable to $m_R$ on the unit circle \cite{Priya}. Her
concentration bound also gives $p_R\le e^{-cR}$  the random plane wave case (Example~\ref{ex:rpw}).
A closed nodal curve inside the disc encloses an extremum, so a
critical-point hole forces the count to vanish despite its positive
limiting density.

\subsection{Lower bound}

\begin{figure}[ht]
\centering
\subfloat{{ \includegraphics[width=7cm]{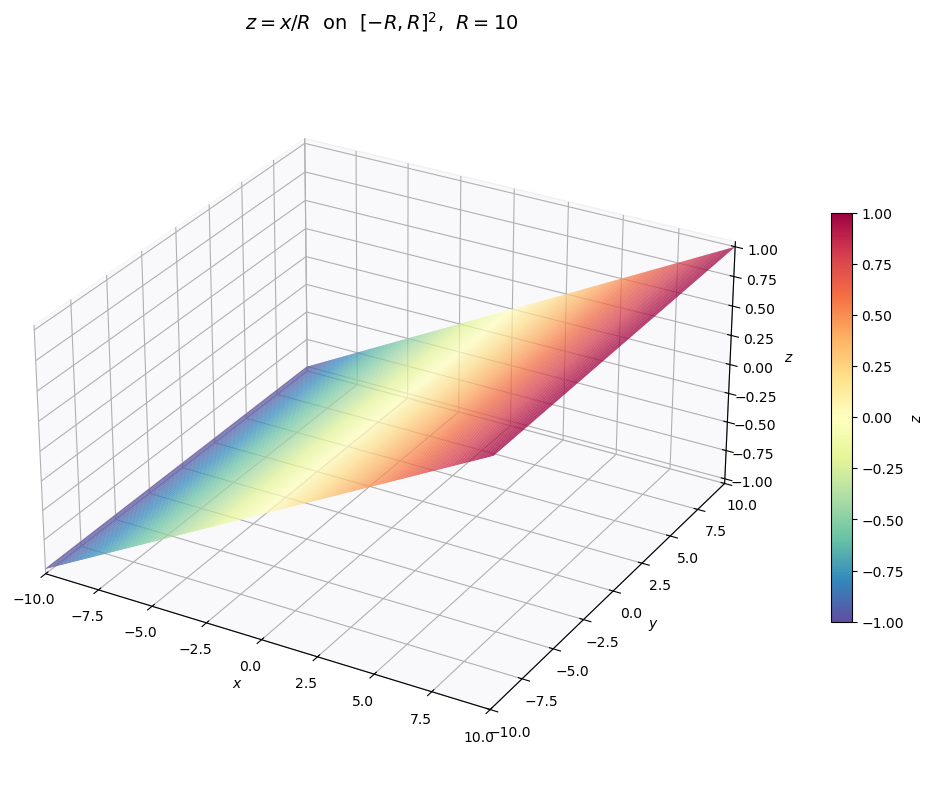}}}% 
\subfloat{{\includegraphics[width=7cm]{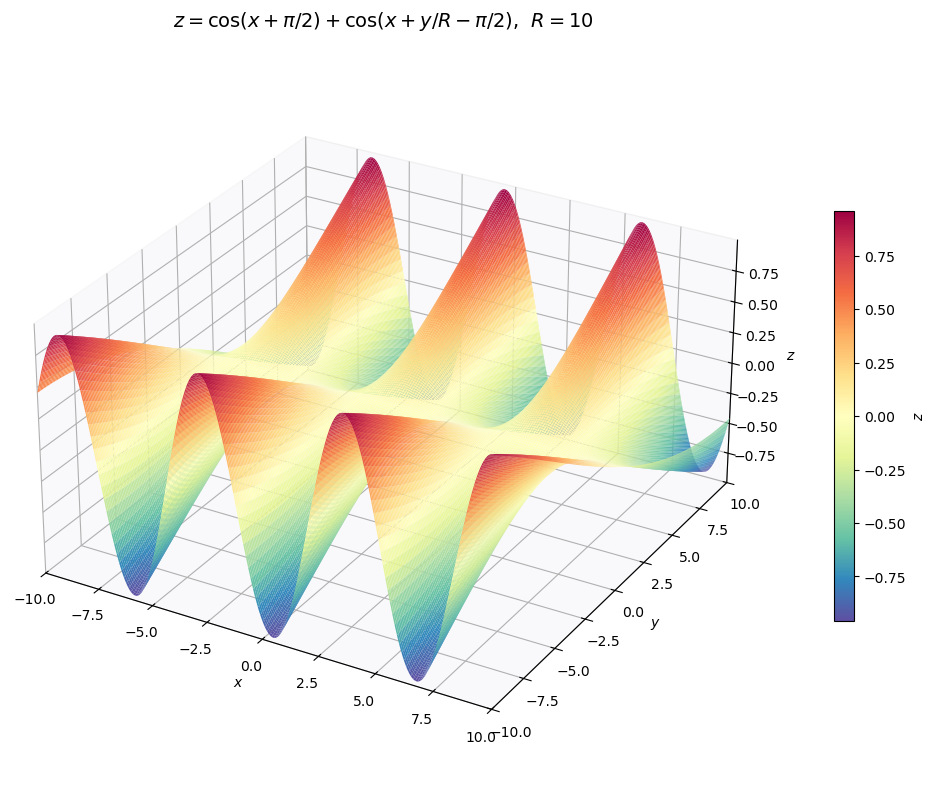}}}%
\caption{Creating a critical point hole; two mechanisms. Left: low frequency wave. Right: superposition of two nearly parallel waves.}
\end{figure}

For the reverse bound, choose $h\in\HH$ with
$\inf_{\overline B_R}|\nabla h|\ge2t$. If $|\nabla f|$ has
supremum at most $t$ on $\overline B_R$, the shifted field $f+h$ has
a critical-point hole. The event controlling $\nabla f$ is symmetric, so
the Cameron--Martin formula gives
\begin{equation}\label{eq:intro-shift}
 I_R\le\tfrac12\|h\|_{\HH}^2+\Psi_R(t),\qquad
 \Psi_R(t)=-\log\PP\Big\{\sup_{\overline B_R}|\nabla f|\le t\Big\}.
\end{equation}

\paragraph{Choosing the shift.}
(a) \emph{Low frequency case:} Frequencies below $1/R$ vary slowly across $B_R$. Weighting them in a
fixed direction yields a shift with a directional derivative of one
sign. If $v_R>0$ is their contribution to the variance of that
derivative, a slope of size $t$ costs at most $Ct^2/v_R$ in squared
Cameron--Martin norm. For $\beta>2$, taking $t$ of order
$\sqrt{\log R}$ ensures that the supremum of the random gradient is at
most $t$ with probability at least $1/2$.

(b) \emph{Away from the origin:} For regular spectra away from zero the construction uses two frequencies
$\xi,\eta$ satisfying \eqref{eq:transverse-pair} at scale $1/(2R)$. Put
$u=(\xi+\eta)/2$ and $v=(\xi-\eta)/2$. The identity
\[
 \cos(u\cdot x)\cos(\pi/4+v\cdot x)
 =\tfrac12\cos(\xi\cdot x+\pi/4)+\tfrac12\cos(\eta\cdot x-\pi/4)
\]
explains the choice. The slow phase $\pi/4+v\cdot x$ stays between
$\pi/6$ and $\pi/3$ on $B_R$. Where the derivative of the fast
oscillation vanishes, the slow factor still varies in a transverse
direction. Together they give a gradient of size at least $c/R$.
Replacing the two frequencies by small spectral neighborhoods and
rescaling gives a Cameron--Martin function of bounded norm whose
gradient is bounded below by an inverse power of $R$
(Section~\ref{sec:lower}).

\paragraph{Estimating the small-ball probability.}
This estimate reduces to the quantified finite-dimensional approximation 
of the reproducing kernel Hilbert spaces (RKHS). For example, on $B_R$ we 
need $O(R)$ functions to approximate the RPW field $f$ in $C^k(B(R))$,
whereas for the two-dimensional Bargmann-Fock field we need $O(R^2)$ terms. 

To  give more details, we approximate the spectral functions
$\xi\mapsto(i\xi)^\alpha e^{ix\cdot\xi}$ for $1\le|\alpha|\le k+1$
and $x\in B_{R+1}$ by a single $n$-dimensional subspace of $L^2(\mu)$.
An approximation error at most $c_d tR^{-d/2}$ ensures that the
gradient of the random remainder has supremum at most $t/2$ with
probability at least $1/2$. Controlling the $n$ Gaussian coordinates
of the projection costs $O(n\log R)$ in \eqref{eq:intro-shift} when
$t$ is an inverse power of $R$ and $n$ grows at most polynomially
(Theorem~\ref{th:rank}). Taylor polynomials give $n=O(R^d)$ for
compact spectra and $n=O(R^{d-1})$ on the unit sphere. On a compact
$s$-regular support, one expansion on each frequency ball of radius
$1/R$ gives $n=O(R^s(\log R)^d)$. Section~\ref{sec:small} proves
these estimates, and Sections~\ref{sec:ahlfors} and~\ref{sec:origin}
combine them with the shifts to prove the exponent theorems.

\textbf{Acknowledgement.} I would like to thank Subhro Ghosh and Stephen Muirhead for several illuminating discussions. 

\textbf{AI disclosure:} ChatGPT 6 was used for reviewing, editing, and streamlining proofs. It was also used to construct 
the Cameron-Martin directions used in the lower bound for $p_R$. The author takes full responsibility for the errors. 

\section{Preliminaries}\label{sec:prelim}

We present standard results in this section, many without proofs by giving references. 

\textbf{Convention:}  Recall $d\ge 2$, $k=\lfloor d/2\rfloor+1$. We work on the path space
$\cC=C^\infty(\R^d;\R)$ with the $\sigma$-algebra $\cB$ generated by point
evaluations. Derivative evaluations are measurable as limits of difference
quotients. On each compact set $Q$, the supremum and infimum of $|\nabla f|$
agree with those over any countable dense subset of $Q$. In particular the hole event
is measurable, by exhaustion of $B_R$ by closed balls. 

Let $\LL$ be the real Hilbert space of Hermitian functions in $L^2(\mu;\C)$.
Thus $g\in\LL$ satisfies $g(-\xi)=\overline{g(\xi)}$ almost everywhere.
For $u,v\in\LL$ the inner product $\langle u,v\rangle=\int u\overline v\dd\mu$
is real by symmetry of $\mu$. Write $\|g\|_2^2=\langle g,g\rangle$, and put
\[
 e_x(\xi)=e^{ix\cdot\xi},\qquad
 D^\alpha e_x(\xi)=(i\xi)^\alpha e^{ix\cdot\xi}.
\]
We denote the variance of the gradient field $\sigma_1^2=\int|\xi|^2\dd\mu(\xi)$. 

Refer \cite[Appendix A]{NS-1} for the basic theory of the smooth Gaussian fields.

\subsection{Spectral representation}

\begin{lemma}[Spectral moments]\label{lem:moments}
For every integer $m\ge0$, $\int|\xi|^{2m}\dd\mu(\xi)<\infty$.
\end{lemma}

Indeed, the spectral moment criterion applied to the smooth stationary
process $t\mapsto f(te_j)$ gives $\int|\xi_j|^{2m}\dd\mu(\xi)<\infty$
for each coordinate $j$ \cite[Chapter 1]{AW}.

Lemma~\ref{lem:moments} ensures that $x\mapsto e_x$ is smooth as an
$\LL$-valued map with the indicated derivatives.

\begin{lemma}[Cameron--Martin functions]\label{lem:hg}
For $g\in\LL$, let $h_g(x)=\langle e_x,g\rangle$.
\begin{itemize}
\item[(a)] $h_g(x)=\int e^{ix\cdot\xi}\,\overline{g(\xi)}\dd\mu(\xi)$ is real.
\item[(b)] $h_g\in\cC$, $D^\alpha h_g(x)=\langle D^\alpha e_x,g\rangle$, and
\[
 |D^\alpha h_g(x)|\le\|\xi^\alpha\|_2\,\|g\|_2,\qquad
 \sup_{x\in\R^d}|\nabla h_g(x)|\le\sigma_1\|g\|_2 .
\]
\item[(c)] $g\mapsto h_g$ is a real-linear isometry from $\LL$ onto
the Cameron--Martin space $\HH$ of $f$.
\item[(d)] For $G\in L^2(\mu;\C)$ its Hermitian part
$G^\herm(\xi)=\tfrac12(G(\xi)+\overline{G(-\xi)})$ is the real orthogonal
projection onto $\LL$. In particular $\|G^\herm\|_2\le\|G\|_2$, and
$h_{G^\herm}(x)=\re\int e^{ix\cdot\xi}\,\overline{G(\xi)}\dd\mu(\xi)$.
\end{itemize}
\end{lemma}

For the spectral description of the reproducing kernel Hilbert space
in (c), see \cite[p.~899]{Beliaev}. On the full parameter space
$\R^d$, uniqueness of the Fourier transform of the finite measure
$\overline g\dd\mu$ gives injectivity. The derivative bounds in (b) are
Cauchy--Schwarz applied to the differentiated integral.

\begin{lemma}[Isonormal representation]\label{lem:iso}
There is a unique linear isometry $W:\LL\to L^2(\Omega,\PP)$ such that
$W(e_x)=f(x)$. The variables $W(g)$ are jointly centered Gaussian with
$\E[W(g)W(g')]=\langle g,g'\rangle$. In particular,
\begin{equation}\label{eq:hg-cov}
 h_g(x)=\E[f(x)W(g)] .
\end{equation}
For each $x$ and each multi-index $\alpha$,
\begin{equation}\label{eq:deriv-rep}
 D^\alpha f(x)=W(D^\alpha e_x)\qquad\text{almost surely.}
\end{equation}
\end{lemma}

This is the canonical Gaussian isometry \cite[Theorem~8.15]{Janson}
under the identification in Lemma~\ref{lem:hg}(c). Differentiating
$x\mapsto W(e_x)$ in mean square gives \eqref{eq:deriv-rep}, since the
paths of $f$ are almost surely smooth.

\subsection{Shifts and concentration}

For $g\in\LL$ and $A\in\cB$, the Cameron--Martin formula in its process
form \cite[Theorem~14.1]{Janson} reads
\[
 \PP\{f+h_g\in A\}
 =\E\big[e^{W(g)-\|g\|_2^2/2}\,\one_{\{f\in A\}}\big].
\]
Averaging the formulas for $g$ and $-g$ on a symmetric event and using
$\cosh(W(g))\ge1$ gives the following bound.

\begin{corollary}[Shifts of symmetric events]\label{cor:translate}
For every $A\in\cB$ with $A=-A$ and every $g\in\LL$,
\begin{equation}\label{eq:translate}
 \PP\{f\in h_g+A\}\ge e^{-\|g\|_2^2/2}\,\PP\{f\in A\}.
\end{equation}
\end{corollary}

\begin{proposition}[Gaussian concentration, {\cite[inequality~(4.9)]{Ledoux}}]\label{prop:conc}
Let $F:\cC\to\R$ be $\cB$-measurable with $\E|F(f)|<\infty$. Suppose
that for some $L>0$,
\begin{equation}\label{eq:F-lip}
 |F(\varphi+h_g)-F(\varphi)|\le L\|g\|_2
 \qquad(\varphi\in\cC,\ g\in\LL).
\end{equation}
Then for each choice of sign and every $u>0$,
\[
 \PP\{\pm(F(f)-\E F(f))\ge u\}\le e^{-u^2/(2L^2)} .
\]
\end{proposition}

\subsection{Gaussian correlation and small balls}

\begin{corollary}[Gradient small balls]\label{cor:gci-field}
Let $Q_1,\dots,Q_N\subset\R^d$ be compact and let $t>0$. Then
\[
 \PP\Big\{\sup_{Q_1\cup\dots\cup Q_N}|\nabla f|\le t\Big\}
 \ge\prod_{j=1}^N\PP\Big\{\sup_{Q_j}|\nabla f|\le t\Big\}>0 .
\]
\end{corollary}

On $Q=\bigcup_jQ_j$, the continuous Gaussian field $\nabla f|_Q$ induces
a centered Gaussian law on $C(Q;\R^d)$. Each constraint
$\sup_{Q_j}|\nabla f|\le t$ defines a closed, convex, symmetric set.
The product bound follows by iterating Royen's Gaussian correlation
inequality \cite{Royen} in its separable Banach space form
\cite[Remark~3(i)]{LM}. Each factor is positive because the support of a
centered Gaussian measure contains the origin \cite[Theorem~3.6.1]{Bogachev}.

\subsection{Local analytic estimates}\label{sec:analytic}

The next two estimates use the Sobolev embedding
$H^k(B(x,\rho))\hookrightarrow L^\infty(B(x,\rho))$ for $k>d/2$,
first for a scalar function and then for each component of its gradient
\cite[Chapter 4]{AF}.

\begin{lemma}[Interior Sobolev inequality]\label{lem:sobolev}
Let $0<\rho\le1$. For every $x\in\R^d$ and every complex-valued $C^k$
function $v$ on a neighborhood of $\overline B(x,\rho)$,
\[
 |v(x)|^2\le C_{d,\rho}\sum_{|\alpha|\le k}\int_{B(x,\rho)}|D^\alpha v(y)|^2\dd y .
\]
\end{lemma}

For $h$ of class $C^{k+1}$ on a neighborhood of a Borel set $S$, write
\[
 \cE(h;S)=\sum_{1\le|\alpha|\le k+1}\int_S|D^\alpha h(y)|^2\dd y .
\]

\begin{corollary}[Uniform bounds for gradients]\label{cor:sobolev}
Let $S_\rho=\{y:\dist(y,S)<\rho\}$ for $S\subset\R^d$ and $0<\rho\le1$.
For every $h\in C^{k+1}(\R^d)$,
\[
 \sup_{x\in S}|\nabla h(x)|^2\le d\,C_{d,\rho}\,\cE(h;S_\rho).
\]
In particular, $\sup_{\overline B_R}|\nabla h|^2\le d\,C_{d,1}\,\cE(h;B_{R+1})$.
\end{corollary}

\begin{lemma}[Fourier decay of a cutoff]\label{lem:decay}
For $\chi\in C_c^\infty(\R^d)$ and every integer $M\ge0$,
$|\widehat\chi(\zeta)|\le C_{\chi,M}(1+|\zeta|)^{-M}$.
\end{lemma}

\begin{proof}
For $|\zeta|\ge1$, integrate by parts $M$ times in a coordinate with
$|\zeta_j|\ge|\zeta|/\sqrt d$. For $|\zeta|<1$, use $\|\chi\|_{L^1}$.
\end{proof}

\begin{lemma}[Sums over dyadic annuli]\label{lem:annuli}
Let $\lambda$ be a positive Borel measure and suppose
$m=\sup_\eta\lambda(B(\eta,r))<\infty$ for some $r>0$. For every $\xi\in\R^d$,
\begin{align*}
 \text{\rm(a)}\quad &\lambda(B(\xi,2^jr))\le4^d 2^{jd}m \qquad(j\ge0),\\
 \text{\rm(b)}\quad &\int_{\R^d}(1+|\xi-\eta|/r)^{-d-1}\dd\lambda(\eta)\le C_d m .
\end{align*}
\end{lemma}

\begin{proof}
The $r$-balls centered at a maximal $r$-separated subset of $B(\xi,2^jr)$
cover that ball. Their concentric $r/2$-balls are disjoint, so volume
comparison bounds their number by $(2^{j+1}+1)^d$. This proves (a).
For (b), the contribution of $B(\xi,r)$ is at most $m$. On each annulus
$2^{j-1}r\le|\xi-\eta|<2^jr$, $j\ge1$, part (a) bounds the contribution
by $C_d 2^{-j}m$.
\end{proof}

\begin{lemma}[Schur's test]\label{lem:schur}
Let $\mu$ be a finite positive Borel measure, let $0\le a\in L^2(\mu)$,
and let $\kappa$ be a bounded Borel kernel with
$|\kappa(\xi,\eta)|=|\kappa(\eta,\xi)|$. For every $g\in L^2(\mu;\C)$,
\begin{align*}
 &\left|\iint a(\xi)g(\xi)\,a(\eta)\overline{g(\eta)}\,\kappa(\xi,\eta)
                    \dd\mu(\xi)\dd\mu(\eta)\right|\\
 &\hspace{2em}\le \|g\|_{L^2(\mu)}^2
          \sup_{\xi}\int|\kappa(\xi,\eta)|a(\eta)^2\dd\mu(\eta).
\end{align*}
\end{lemma}

\begin{proof}
Use $2uv\le u^2+v^2$ with $u=|g(\xi)|a(\eta)$ and
$v=|g(\eta)|a(\xi)$. The two terms have equal integrals against
$|\kappa(\xi,\eta)|\dd\mu(\xi)\dd\mu(\eta)$ by symmetry.
\end{proof}

\begin{lemma}[Taylor remainder for the exponential]\label{lem:taylor}
For $y\in\R$ and every integer $M\ge0$,
\[
 \Big|e^{iy}-\sum_{m=0}^M\frac{(iy)^m}{m!}\Big|\le\frac{|y|^{M+1}}{(M+1)!}
 \le\Big(\frac{e|y|}{M+1}\Big)^{M+1}.
\]
\end{lemma}

\begin{proof}
Use Taylor's integral remainder, $|e^{it}|=1$ for real $t$, and
$n!\ge(n/e)^n$ for $n=M+1$.
\end{proof}

\section{Proof of the general upper bound}\label{sec:master}

In this section we prove Theorem~\ref{th:upper}. We assume throughout that
$\supp\mu$ spans $\R^d$. Nothing in the argument uses $d\ge2$.

\subsection{The restriction estimate}

Lemma~\ref{lem:hg}(b) bounds the gradient of a unit Cameron--Martin
function pointwise by $\sigma_1$. Averaging its squared derivatives over
a ball gives a bound that depends on the radius through $m_R$. The
proof writes the derivative energy as a quadratic form whose kernel
decays when the frequency separation exceeds $1/R$.

Recall that $\LL$ is the set of Hermitian functions in $L^2(\mu;\C)$.

\begin{lemma}[Restriction estimate]\label{lem:rest}
There is a constant $C_0$, depending only on $d$, such that for every
$g\in\LL$ and every $R>0$,
\begin{equation}\label{eq:rest}
 \cE(h_g;B_{2R})=\sum_{1\le|\alpha|\le k+1}\int_{B_{2R}}|D^\alpha h_g(x)|^2\dd x
 \le C_0\,R^d\,m_R\,\|g\|_2^2 .
\end{equation}
\end{lemma}

\begin{proof}
Fix a function $\chi\in C_c^\infty(\R^d)$ with $\chi\ge0$ and
$\chi=1$ on $B_2$, and put $\chi_R(x)=\chi(x/R)$. Then $\chi_R\ge0$ and
$\chi_R=1$ on $B_{2R}$. Fix a multi-index $\alpha$ with
$1\le|\alpha|\le k+1$. It suffices to show that
\begin{equation}\label{eq:rest-alpha}
 \int_{\R^d}\chi_R(x)|D^\alpha h_g(x)|^2\dd x\le C\,R^d\,m_R\,\|g\|_2^2
\end{equation}
with $C$ depending only on $d$, and then to sum over the at most
$(k+2)^d$ multi-indices $\alpha$.

\emph{Step 1: a quadratic form.} By Lemma~\ref{lem:hg}(b),
\[
 D^\alpha h_g(x)=\int(i\xi)^\alpha\,\overline{g(\xi)}\,e^{ix\cdot\xi}\dd\mu(\xi).
\]
Multiplying this by its complex conjugate, written with integration variable
$\eta$, we get
\[
 |D^\alpha h_g(x)|^2=\iint(i\xi)^\alpha\overline{g(\xi)}\;
 \overline{(i\eta)^\alpha\overline{g(\eta)}}\;e^{ix\cdot(\xi-\eta)}
 \dd\mu(\xi)\dd\mu(\eta).
\]
The function $|\xi^\alpha||g(\xi)|$ is $\mu$-integrable and $\chi_R$ is
integrable, so we may multiply by $\chi_R(x)$, integrate over $x$ and apply
Fubini's theorem. With
\[
 \kappa_R(\zeta)=\int_{\R^d}\chi_R(x)e^{ix\cdot\zeta}\dd x
 =R^d\,\widehat\chi(-R\zeta)
\]
this gives
\begin{equation}\label{eq:quadform}
 \int\chi_R|D^\alpha h_g|^2\dd x
 =\iint(i\xi)^\alpha\overline{g(\xi)}\;
 \overline{(i\eta)^\alpha\overline{g(\eta)}}\;\kappa_R(\xi-\eta)
 \dd\mu(\xi)\dd\mu(\eta).
\end{equation}

\emph{Step 2: the kernel.} By Lemma~\ref{lem:decay} with $M=d+1$,
\begin{equation}\label{eq:kernel}
 |\kappa_R(\zeta)|\le C_\chi\,R^d\,(1+R|\zeta|)^{-d-1}\qquad(\zeta\in\R^d),
\end{equation}
where $C_\chi$ depends only on $\chi$, hence only on $d$. Moreover
$\kappa_R(-\zeta)=\overline{\kappa_R(\zeta)}$ because $\chi_R$ is real.

\emph{Step 3: Schur's test.} Write $(i\xi)^\alpha\overline{g(\xi)}
=a(\xi)\tilde g(\xi)$ with $a(\xi)=|\xi^\alpha|$ and $|\tilde g|=|g|$. We
take $\tilde g=(i\xi)^\alpha\overline g/|\xi^\alpha|$ where
$\xi^\alpha\ne0$ and $\tilde g=\overline g$ elsewhere. Then
\eqref{eq:quadform} is the double integral of Lemma~\ref{lem:schur}
with the kernel $\kappa(\xi,\eta)=\kappa_R(\xi-\eta)$, which is bounded and
satisfies $|\kappa(\xi,\eta)|=|\kappa(\eta,\xi)|$. The lemma and
\eqref{eq:kernel} give
\[
 \int\chi_R|D^\alpha h_g|^2\dd x
 \le\|g\|_2^2\ \sup_{\xi}\int C_\chi R^d(1+R|\xi-\eta|)^{-d-1}
 |\eta^\alpha|^2\dd\mu(\eta).
\]

\emph{Step 4: local mass.} Since $1\le|\alpha|\le k+1$,
\[
 |\eta^\alpha|^2\le|\eta|^{2|\alpha|}=|\eta|^2\,|\eta|^{2(|\alpha|-1)}
 \le|\eta|^2(1+|\eta|^2)^k ,
\]
so $|\eta^\alpha|^2\dd\mu(\eta)\le\dd\nu(\eta)$ with $\nu$ as in
\eqref{eq:mass}. Lemma~\ref{lem:annuli}(b), applied to $\lambda=\nu$ with
$r=1/R$ and $m=m_R$, bounds the supremum above by $C_\chi C_dR^dm_R$. This
proves \eqref{eq:rest-alpha}.
\end{proof}

\begin{remark}[Strichartz's Fourier estimate]\label{rem:strichartz}
Suppose $\lambda(B(\eta,r))\le A r^s$ for all $\eta\in\R^d$ and
$0<r\le1$, where $0<s\le d$ and $\lambda$ is a finite positive measure.
For $E_\lambda u(x)=\int e^{ix\cdot\xi}u(\xi)\dd\lambda(\xi)$,
Strichartz's estimate \cite{Strichartz} gives
\[
 \sup_{y\in\R^d}\int_{B(y,R)} |E_\lambda u|^2\dd x
 \le C R^{d-s}\|u\|_{L^2(\lambda)}^2,\qquad R\ge1 .
\]
To see the connection with Theorem~\ref{th:upper}, represent a
Cameron--Martin function as $h_g(x)=\int e^{ix\cdot\xi}\overline g\dd\mu$,
with $g\in L^2(\mu)$ as in Lemma~\ref{lem:hg}.
For $1\le|\alpha|\le k+1$, $D^\alpha h_g=E_\nu u_\alpha$, with
$u_\alpha\dd\nu=(i\xi)^\alpha\overline g\dd\mu$ and
$\|u_\alpha\|_{L^2(\nu)}\le\|g\|_{L^2(\mu)}$ by \eqref{eq:mass}.
Lemma~\ref{lem:rest} gives the corresponding energy bound
$CR^d m_R\|g\|_{L^2(\mu)}^2$ at each scale. When $\nu$ satisfies the
growth condition above, $m_R\le AR^{-s}$ recovers Strichartz's power
$R^{d-s}$, and the general upper bound gives $p_R\le e^{-cR^s}$ for a
spanning spectrum.
\end{remark}

\subsection{A statistic that detects local maxima}

\begin{lemma}\label{lem:Kmax}
There is $\rho\in(0,1]$ such that
\[
 \theta:=K(0)-\max_{|x|=\rho}K(x)>0 .
\]
\end{lemma}

\begin{proof}
Since $K$ is real, $K(x)=\int\cos(x\cdot\xi)\dd\mu(\xi)$. The inequality
$1-\cos y\ge y^2/2-y^4/24$, valid for all real $y$, gives
\[
 K(0)-K(x)=\int\big(1-\cos(x\cdot\xi)\big)\dd\mu(\xi)
 \ge\frac12\int(x\cdot\xi)^2\dd\mu(\xi)-\frac{|x|^4}{24}\int|\xi|^4\dd\mu(\xi).
\]
Let $\lambda_0=\min_{|u|=1}\int(u\cdot\xi)^2\dd\mu(\xi)$. The minimum is
attained at some unit vector $u_0$, by continuity. If $\lambda_0$ were zero,
then $u_0\cdot\xi=0$ for $\mu$-almost every $\xi$, so the closed hyperplane
orthogonal to $u_0$ would have full measure and would contain $\supp\mu$.
This contradicts the spanning hypothesis. Hence $\lambda_0>0$, and in
particular $M_4=\int|\xi|^4\dd\mu>0$. For $|x|^2\le6\lambda_0/M_4$ we obtain
$K(0)-K(x)\ge\lambda_0|x|^2/4$. The lemma holds with
$\rho=\min\{1,(6\lambda_0/M_4)^{1/2}\}$ and $\theta\ge\lambda_0\rho^2/4$.
\end{proof}

From now on $\rho$ and $\theta$ are fixed as in Lemma~\ref{lem:Kmax}. For
$\varphi\in\cC$ define the \emph{score} of the ball
$\overline B(0,\rho)$ by
\[
 S(\varphi)=\min\Big\{1,\ \big[\varphi(0)-\max_{|x|=\rho}\varphi(x)\big]_+\Big\},
\]
where $[y]_+=\max\{y,0\}$. If $S(\varphi)>0$, then the maximum of $\varphi$
over the compact ball $\overline B(0,\rho)$ is not attained on the boundary
sphere, so it is attained at an interior point, which is a critical point
of $\varphi$.

\begin{lemma}[The mean score is positive]\label{lem:score}
$s_0:=\E\,S(f)>0$.
\end{lemma}

\begin{proof}
The constant function $1$ belongs to $\LL$, with $\|1\|_2^2=\mu(\R^d)=K(0)$
and $h_1=K$ by Lemma~\ref{lem:hg}(a). For $M>0$ the set
$A_M=\{\varphi\in\cC:\sup_{|x|\le\rho}|\varphi(x)|\le M\}$ is symmetric
and belongs to $\cB$. Since $\sup_{|x|\le\rho}|f|$ is almost surely finite,
we can fix $M$ with $\PP\{f\in A_M\}\ge1/2$. Let $\tau=(2M+1)/\theta$ and
$g=\tau\cdot1$, so that $h_g=\tau K$. If $\varphi=\tau K+\psi$ with
$\psi\in A_M$, then
\[
 \varphi(0)-\max_{|x|=\rho}\varphi(x)
 \ge\tau K(0)-M-\tau\max_{|x|=\rho}K(x)-M=\tau\theta-2M=1,
\]
so $S(\varphi)=1$. By Corollary~\ref{cor:translate},
\[
 s_0\ge\PP\{f\in h_g+A_M\}\ge e^{-\tau^2K(0)/2}\,\PP\{f\in A_M\}
 \ge\tfrac12e^{-\tau^2K(0)/2}>0 .\qedhere
\]
\end{proof}

\subsection{Proof of Theorem~\ref{th:upper}}

Let $R\ge4$.

\emph{Step 1: the test balls.} Choose a maximal set of points
$z_1,\dots,z_N$ in $B_{R-2\rho}$ with mutual distances at least $4\rho$.
The balls $B(z_j,2\rho)$ are pairwise disjoint and contained in $B_R$. By
maximality the balls $B(z_j,4\rho)$ cover $B_{R-2\rho}$. Comparing volumes
and using $R-2\rho\ge R/2$,
\begin{equation}\label{eq:N}
 N\ge\Big(\frac{R-2\rho}{4\rho}\Big)^d\ge\Big(\frac R{8\rho}\Big)^d .
\end{equation}
Let $D_j=\overline B(z_j,\rho)$, with boundary sphere $\partial D_j$, and
define for $\varphi\in\cC$
\[
 S_j(\varphi)=\min\Big\{1,\ \big[\varphi(z_j)-\max_{\partial D_j}\varphi\big]_+\Big\},
 \qquad
 F(\varphi)=\frac1N\sum_{j=1}^NS_j(\varphi).
\]
Thus $S_j(\varphi)=S(\varphi(z_j+\cdot\,))$, and $F$ is a $\cB$-measurable
function with values in $[0,1]$.

\emph{Step 2: $F$ vanishes on the hole event.} Suppose that $S_j(f)>0$ for
some $j$. As observed after Lemma~\ref{lem:Kmax}, $f$ then has a critical
point in the open ball $B(z_j,\rho)\subset B_R$. Hence, on the event that
$\nabla f$ has no zero in $B_R$, all the scores vanish and $F(f)=0$.

\emph{Step 3: the mean of $F$.} By stationarity the random function
$f(z_j+\cdot\,)$ has the same law as $f$, so $\E S_j(f)=\E S(f)=s_0$ for
every $j$, and $\E F(f)=s_0$. By Lemma~\ref{lem:score}, $s_0>0$, and $s_0$
does not depend on $R$.

\emph{Step 4: the effect of a shift on one score.} Let
$\varphi,h\in\cC$. The function $y\mapsto\min\{1,[y]_+\}$ is $1$-Lipschitz,
so
\[
 |S_j(\varphi+h)-S_j(\varphi)|
 \le\Big|h(z_j)-\Big(\max_{\partial D_j}(\varphi+h)-\max_{\partial D_j}\varphi\Big)\Big| .
\]
The difference of the two maxima lies between $\min_{\partial D_j}h$ and
$\max_{\partial D_j}h$. Therefore the right-hand side is at most
$\max_{y\in\partial D_j}|h(z_j)-h(y)|$. By the mean value theorem along
the segment from $z_j$ to $y$, which is contained in $D_j$ and has length
$\rho$, we conclude that
\begin{equation}\label{eq:one-score}
 |S_j(\varphi+h)-S_j(\varphi)|\le\rho\,\sup_{D_j}|\nabla h| .
\end{equation}

\emph{Step 5: the Lipschitz constant of $F$.} Let $g\in\LL$ and $h=h_g$.
Corollary~\ref{cor:sobolev}, applied with $S=D_j$ and with $\rho$ as the
radius, gives
\[
 \sup_{D_j}|\nabla h|^2\le d\,C_{d,\rho}\,\cE\big(h;B(z_j,2\rho)\big).
\]
The balls $B(z_j,2\rho)$ are disjoint and contained in $B_R\subset B_{2R}$.
Summing over $j$ and applying Lemma~\ref{lem:rest},
\begin{equation}\label{eq:sum-sup}
 \sum_{j=1}^N\sup_{D_j}|\nabla h|^2\le d\,C_{d,\rho}\,\cE(h;B_{2R})
 \le d\,C_{d,\rho}\,C_0\,R^d\,m_R\,\|g\|_2^2 .
\end{equation}
By \eqref{eq:one-score}, the Cauchy--Schwarz inequality, \eqref{eq:sum-sup}
and \eqref{eq:N},
\begin{align*}
 |F(\varphi+h_g)-F(\varphi)|
 &\le\frac\rho N\sum_{j=1}^N\sup_{D_j}|\nabla h|
 \le\frac\rho{\sqrt N}\Big(\sum_{j=1}^N\sup_{D_j}|\nabla h|^2\Big)^{1/2}\\
 &\le\rho\Big(\frac{8\rho}R\Big)^{d/2}
   \big(d\,C_{d,\rho}\,C_0\,R^d\,m_R\big)^{1/2}\|g\|_2
 =C_1\sqrt{m_R}\,\|g\|_2 ,
\end{align*}
where $C_1=\rho(8\rho)^{d/2}(d\,C_{d,\rho}C_0)^{1/2}$ does not depend on $R$.
Thus $F$ satisfies the hypothesis \eqref{eq:F-lip} of
Proposition~\ref{prop:conc} with $L=C_1\sqrt{m_R}$. Note that $m_R>0$,
because $\nu=0$ would force $\mu$ to be concentrated at the origin.

\emph{Step 6: concentration.} By Steps 2 and 3 and
Proposition~\ref{prop:conc} with $u=s_0$,
\[
 p_R\le\PP\{F(f)=0\}\le\PP\{F(f)\le\E F(f)-s_0\}
 \le\exp\Big(-\frac{s_0^2}{2C_1^2\,m_R}\Big).
\]
This is \eqref{eq:upper} with $c=s_0^2/(2C_1^2)$ and $R_0=4$. \qed

\section{Lower bounds from deterministic shifts}\label{sec:lower}

We now turn to lower bounds on the hole probability, that is, upper bounds
on $I_R$. For $R>0$ and $t>0$ let
\[
 \Psi_R(t)=-\log\PP\Big\{\sup_{\overline B_R}|\nabla f|\le t\Big\}.
\]
By Corollary~\ref{cor:gci-field} this is finite, and it is nonincreasing in
$t$.

\subsection{The shift inequality}

\begin{theorem}[Shift inequality]\label{th:shift}
Let $R>0$, $t>0$, and let $g\in\LL$ satisfy
$\inf_{x\in\overline B_R}|\nabla h_g(x)|\ge2t$. Then
\begin{equation}\label{eq:shift}
 I_R\le\tfrac12\|g\|_2^2+\Psi_R(t).
\end{equation}
\end{theorem}

\begin{proof}
The set $A=\{\varphi\in\cC:\sup_{\overline B_R}|\nabla\varphi|\le t\}$
belongs to $\cB$ and is symmetric. If $\varphi\in h_g+A$, then for every
$x\in\overline B_R$,
\[
 |\nabla\varphi(x)|\ge|\nabla h_g(x)|-|\nabla(\varphi-h_g)(x)|\ge2t-t>0 .
\]
Hence the event $\{f\in h_g+A\}$ is contained in the hole event, and
Corollary~\ref{cor:translate} gives
\[
 p_R\ge\PP\{f\in h_g+A\}\ge e^{-\|g\|_2^2/2}\,\PP\{f\in A\}
 =\exp\big(-\tfrac12\|g\|_2^2-\Psi_R(t)\big).\qedhere
\]
\end{proof}

In other words, $I_R\le\frac12J_R(t)+\Psi_R(t)$ for every $t>0$, where
$J_R(t)$ is the infimum of $\|g\|_2^2$ over all $g\in\LL$ with
$\inf_{\overline B_R}|\nabla h_g|\ge2t$. The remainder of this section
provides tools for estimating the two terms.

\subsection{The small-ball term and finite-rank approximation}

For a finite-dimensional real-linear subspace $V\subset\LL$ let $P_V$ be
the orthogonal projection of $\LL$ onto $V$ and set the error term
\begin{equation}\label{eq:ERV}
 E_R(V)=\max_{1\le|\alpha|\le k+1}\ \sup_{x\in B_{R+1}}
       \big\|(1-P_V)D^\alpha e_x\big\|_2 .
\end{equation}
This is the largest distance in $\LL$ from $V$ to one of the functions
$D^\alpha e_x(\xi)=(i\xi)^\alpha e^{ix\cdot\xi}$ with $|x|<R+1$ and
$1\le|\alpha|\le k+1$. 

Recall the notation $\sigma_1^2=\int|\xi|^2\dd\mu(\xi)$. 

\begin{theorem}[Finite-rank bound for the small-ball term]\label{th:rank}
There is a constant $c_d>0$, depending only on $d$, with the following
property. Let $R\ge1$ and $t>0$, and let $V\subset\LL$ be a real-linear
subspace of finite dimension $n$ such that
\begin{equation}\label{eq:rank-hyp}
 R^{d/2}E_R(V)\le c_d\,t .
\end{equation}
Then
\begin{equation}\label{eq:rank}
 \Psi_R(t)\le\log2+n\log\Big(3+\frac{6\sigma_1\sqrt n}{t}\Big).
\end{equation}
\end{theorem}

\begin{proof}
If $\sigma_1=0$ then $\mu$ is concentrated at the origin, $\nabla f$
vanishes identically almost surely, and $\Psi_R(t)=0$. Assume $\sigma_1>0$.

\emph{Step 1: decomposition.} Let $v_1,\dots,v_n$ be an orthonormal basis of
$V$ and put $Z_i=W(v_i)$. These are independent standard Gaussian variables.
Define
\[
 f_V=\sum_{i=1}^nZ_ih_{v_i},\qquad f_\perp=f-f_V .
\]
Both are random elements of $\cC$. For each $x$ and $\alpha$,
Lemma~\ref{lem:hg}(b) gives
\[
 D^\alpha f_V(x)=\sum_{i=1}^nZ_i\langle D^\alpha e_x,v_i\rangle=W(P_VD^\alpha e_x).
\]
Together with \eqref{eq:deriv-rep} this shows that, almost surely,
\begin{equation}\label{eq:perp}
 D^\alpha f_\perp(x)=W\big((1-P_V)D^\alpha e_x\big).
\end{equation}
In particular $f_\perp(x)=W((1-P_V)e_x)$ is uncorrelated with
$Z_1,\dots,Z_n$. All these variables are jointly Gaussian, so the random
function $f_\perp$ is independent of $(Z_1,\dots,Z_n)$, hence of $f_V$.

\emph{Step 2: the part orthogonal to $V$.} By \eqref{eq:perp} and the
definition \eqref{eq:ERV},
$\E|D^\alpha f_\perp(y)|^2\le E_R(V)^2$ for $y\in B_{R+1}$ and
$1\le|\alpha|\le k+1$. Corollary~\ref{cor:sobolev} and Tonelli's theorem
give
\[
 \E\sup_{\overline B_R}|\nabla f_\perp|^2
 \le d\,C_{d,1}\sum_{1\le|\alpha|\le k+1}\int_{B_{R+1}}\E|D^\alpha f_\perp(y)|^2\dd y
 \le C_2\,R^d\,E_R(V)^2 ,
\]
where $C_2=d\,C_{d,1}(k+2)^d2^d|B_1|$ depends only on $d$, and we used
$|B_{R+1}|\le2^dR^d|B_1|$ for $R\ge1$. Let $c_d=(8C_2)^{-1/2}$. By
Chebyshev's inequality and \eqref{eq:rank-hyp},
\[
 \PP\Big\{\sup_{\overline B_R}|\nabla f_\perp|>\frac t2\Big\}
 \le\frac{4C_2R^dE_R(V)^2}{t^2}\le\frac12 .
\]

\emph{Step 3: the part in $V$.} For a unit vector $u$ and $x\in\R^d$, the
Cauchy--Schwarz inequality in $\R^n$ and Bessel's inequality give
\[
 |\partial_uf_V(x)|=\Big|\sum_iZ_i\langle\partial_ue_x,v_i\rangle\Big|
 \le|Z|\,\|P_V\partial_ue_x\|_2\le|Z|\,\|\partial_ue_x\|_2
 \le\sigma_1|Z| ,
\]
where $\partial_ue_x(\xi)=i(u\cdot\xi)e^{ix\cdot\xi}$ and $|Z|$ is the
Euclidean norm of $(Z_1,\dots,Z_n)$. Hence
$\sup_{\R^d}|\nabla f_V|\le\sigma_1|Z|$. If $|Z_i|\le t/(2\sigma_1\sqrt n)$
for every $i$, then $|Z|\le t/(2\sigma_1)$ and
$\sup|\nabla f_V|\le t/2$. For a standard Gaussian variable $Z_1$ and
$s>0$, the density is at least $e^{-1/2}/\sqrt{2\pi}>1/6$ on $[-1,1]$, so
$\PP\{|Z_1|\le s\}\ge\min\{s,1\}/3$. With $s=t/(2\sigma_1\sqrt n)$,
\[
 \PP\Big\{\sup_{\overline B_R}|\nabla f_V|\le\frac t2\Big\}
 \ge\Big(\frac{\min\{s,1\}}3\Big)^n
 \ge\Big(3+\frac{6\sigma_1\sqrt n}t\Big)^{-n} .
\]

\emph{Step 4: conclusion.} By the triangle inequality and the independence
of $f_V$ and $f_\perp$,
\[
 \PP\Big\{\sup_{\overline B_R}|\nabla f|\le t\Big\}
 \ge\PP\Big\{\sup_{\overline B_R}|\nabla f_V|\le\frac t2\Big\}\,
    \PP\Big\{\sup_{\overline B_R}|\nabla f_\perp|\le\frac t2\Big\}
 \ge\frac12\Big(3+\frac{6\sigma_1\sqrt n}t\Big)^{-n} .
\]
Taking negative logarithms gives \eqref{eq:rank}.
\end{proof}

\subsection{A low-frequency slope}

The simplest function with nonvanishing gradient is a linear one. The next
proposition shows that the spectral mass within distance $\delta/R$ of the
origin produces a function which, on $\overline B_R$, is as good as linear.

\begin{proposition}[A low-frequency slope]\label{prop:slope}
Fix $0<\delta<\pi/2$. Let $R>0$, let $u\in\R^d$ be a unit vector, and
suppose that
\[
 v_R(u)=\int_{\{|\xi|\le\delta/R\}}(u\cdot\xi)^2\dd\mu(\xi)>0 .
\]
\begin{itemize}
\item[(a)] For every $b>0$ there is $g\in\LL$ with
\begin{equation}\label{eq:tilt}
 \|g\|_2^2=\frac{b^2}{v_R(u)}\qquad\text{and}\qquad
 \inf_{x\in\overline B_R}\partial_uh_g(x)\ge b\cos\delta .
\end{equation}
\item[(b)] There is a constant $C$, depending on $d$, $\delta$ and the law
of $f$ but not on $u$ or $R$, such that for all $R\ge1$,
\begin{equation}\label{eq:slopebounds}
 I_R\le\frac{C\log(2+R)}{v_R(u)}+\log2
 \qquad\text{and}\qquad
 I_R\le\frac{C}{v_R(u)}+C\,R^d .
\end{equation}
\end{itemize}
\end{proposition}

\begin{proof}
Write $v=v_R(u)$.

(a) Let $g(\xi)=i\,(b/v)\,(u\cdot\xi)\,\one_{\{|\xi|\le\delta/R\}}$. Then
$g(-\xi)=\overline{g(\xi)}$, so $g\in\LL$, and
$\|g\|_2^2=(b/v)^2v=b^2/v$. By Lemma~\ref{lem:hg}(b),
\begin{align*}
 \partial_uh_g(x)&=\int i(u\cdot\xi)e^{ix\cdot\xi}\,\overline{g(\xi)}\dd\mu(\xi)
 =\frac bv\int_{\{|\xi|\le\delta/R\}}(u\cdot\xi)^2e^{ix\cdot\xi}\dd\mu(\xi)\\
 &=\frac bv\int_{\{|\xi|\le\delta/R\}}(u\cdot\xi)^2\cos(x\cdot\xi)\dd\mu(\xi),
\end{align*}
where the last equality holds because the left-hand side is real. If
$|x|\le R$ and $|\xi|\le\delta/R$ then $|x\cdot\xi|\le\delta<\pi/2$ and
$\cos(x\cdot\xi)\ge\cos\delta$. Hence
$\partial_uh_g(x)\ge(b/v)\,v\cos\delta=b\cos\delta$.

(b) Since $v>0$ we have $\sigma_1>0$. Let $\mathcal Q_R$ be the family of
cubes $z+[0,1]^d$, $z\in\Z^d$, that meet $\overline B_R$. These cubes cover
$\overline B_R$ and are contained in $[-R-1,R+1]^d$, so their number is at
most $(2R+2)^d\le(4R)^d$.

\emph{First bound.} Let $Q_0=[0,1]^d$ and $M_1=\E\sup_{Q_0}|\nabla f|$. This
is finite. Indeed, Corollary~\ref{cor:sobolev} bounds
$\sup_{Q_0}|\nabla f|^2$ by a constant times the gradient energy of $f$ on
a bounded set, and
$\E|D^\alpha f(y)|^2=\int|\xi^\alpha|^2\dd\mu<\infty$ by
\eqref{eq:deriv-rep}. By stationarity $\sup_Q|\nabla f|$ has the same law
for every $Q\in\mathcal Q_R$. The functional
$F(\varphi)=\sup_{Q}|\nabla\varphi|$ satisfies
$|F(\varphi+h_g)-F(\varphi)|\le\sup_Q|\nabla h_g|\le\sigma_1\|g\|_2$ by
Lemma~\ref{lem:hg}(b). Proposition~\ref{prop:conc} and a union bound over
$\mathcal Q_R$ give, for every $s>0$,
\[
 \PP\Big\{\sup_{\overline B_R}|\nabla f|\ge M_1+s\Big\}
 \le(4R)^d\,e^{-s^2/(2\sigma_1^2)} .
\]
The right-hand side equals $1/2$ for
$s=s_R:=\sigma_1\big(2\log(2(4R)^d)\big)^{1/2}$. Put $t_R=M_1+s_R$. Then
$\Psi_R(t_R)\le\log2$, and $t_R^2\le2M_1^2+2s_R^2\le C'\log(2+R)$ for
$R\ge1$. Apply (a) with $b=2t_R/\cos\delta$. The resulting $g$ satisfies
$|\nabla h_g|\ge\partial_uh_g\ge2t_R$ on $\overline B_R$, and
Theorem~\ref{th:shift} gives
\[
 I_R\le\frac{b^2}{2v}+\Psi_R(t_R)
 \le\frac{2C'\log(2+R)}{v\cos^2\delta}+\log2 .
\]

\emph{Second bound.} By Corollary~\ref{cor:gci-field} and stationarity, the
number $q_1=\PP\{\sup_{Q}|\nabla f|\le1\}$ is positive and is the same for
every $Q\in\mathcal Q_R$, and
\[
 \PP\Big\{\sup_{\overline B_R}|\nabla f|\le1\Big\}
 \ge\PP\Big\{\sup_{\bigcup\mathcal Q_R}|\nabla f|\le1\Big\}
 \ge q_1^{(4R)^d} .
\]
Thus $\Psi_R(1)\le(4R)^d\log(1/q_1)$. Apply (a) with $b=2/\cos\delta$ and
Theorem~\ref{th:shift} with $t=1$:
\[
 I_R\le\frac{2}{v\cos^2\delta}+(4R)^d\log(1/q_1).\qedhere
\]
\end{proof}

\subsection{Two nearly parallel waves}

When the spectrum has no mass near the origin, there are no slowly varying
Cameron--Martin functions. The substitute is a pair of plane waves with
nearby frequencies.

\begin{lemma}[Two-wave profile]\label{lem:twowave}
Let $R>0$ and let $\xi,\eta\in\R^d$ satisfy $|\xi-\eta|\le1/(2R)$. Put
$u=(\xi+\eta)/2$, $v=(\xi-\eta)/2$ and
\begin{equation}\label{eq:twowave}
 F(x)=\cos(u\cdot x)\cos\big(\tfrac\pi4+v\cdot x\big)
 =\tfrac12\cos\big(\xi\cdot x+\tfrac\pi4\big)
  +\tfrac12\cos\big(\eta\cdot x-\tfrac\pi4\big).
\end{equation}
Then
\[
 \inf_{|x|\le R}|\nabla F(x)|\ge\tfrac12\,s(u,v),\qquad
 s(u,v):=\min\big\{|w_1u+w_2v|:(w_1,w_2)\in\R^2,\ w_1^2+w_2^2=1\big\}.
\]
Moreover:
\begin{itemize}
\item[(i)] if $u\cdot v=0$, then $s(u,v)=\min\{|u|,|v|\}$;
\item[(ii)] if $\xi\ne0$, then
$\displaystyle s(u,v)\ge\frac{|\xi|\,\dist(\eta,\R\xi)}{\sqrt2\,(|\xi|^2+|\eta|^2)^{1/2}}$.
\end{itemize}
\end{lemma}

\begin{proof}
The second expression for $F$ follows from
$\cos a\cos b=\frac12\cos(a+b)+\frac12\cos(a-b)$ with $a=u\cdot x$ and
$b=\frac\pi4+v\cdot x$, since $u+v=\xi$ and $u-v=\eta$. Let
$\phi(x)=\frac\pi4+v\cdot x$. Differentiating the product,
\[
 -\nabla F(x)=w_1(x)\,u+w_2(x)\,v,\qquad
 w_1=\sin(u\cdot x)\cos\phi,\quad w_2=\cos(u\cdot x)\sin\phi .
\]
Let $|x|\le R$. Then $|v\cdot x|\le|v|R\le1/4$. Since
$\frac14<\frac\pi{12}$, the phase $\phi(x)$ lies strictly between $\pi/6$
and $\pi/3$, so $\cos\phi(x)>1/2$ and $\sin\phi(x)>1/2$. Consequently
$w_1^2+w_2^2\ge\frac14(\sin^2(u\cdot x)+\cos^2(u\cdot x))=\frac14$, and by
homogeneity $|\nabla F(x)|\ge(w_1^2+w_2^2)^{1/2}s(u,v)\ge\frac12s(u,v)$.

(i) If $u\cdot v=0$ then $|w_1u+w_2v|^2=w_1^2|u|^2+w_2^2|v|^2$, whose
minimum over the unit circle is $\min\{|u|^2,|v|^2\}$.

(ii) We have $|w_1u+w_2v|^2=w^{\mathsf T}\Gamma w$, where
$\Gamma=\Gamma(u,v)$ is the Gram matrix with entries $|u|^2$, $u\cdot v$,
$u\cdot v$, $|v|^2$. Let $0\le\lambda_-\le\lambda_+$ be its eigenvalues, so
that $s(u,v)^2=\lambda_-$. Since
$\lambda_+\le\lambda_-+\lambda_+=|u|^2+|v|^2$ and
$\lambda_-\lambda_+=\det\Gamma$, we get
$s(u,v)^2\ge\det\Gamma(u,v)/(|u|^2+|v|^2)$ when $(u,v)\ne(0,0)$. The pair
$(u,v)$ is obtained from $(\xi,\eta)$ by a linear substitution with matrix
$\frac12\big(\begin{smallmatrix}1&1\\1&-1\end{smallmatrix}\big)$ of
determinant $-\frac12$, so
$\det\Gamma(u,v)=\frac14\det\Gamma(\xi,\eta)$. Finally
$\det\Gamma(\xi,\eta)=|\xi|^2|\eta|^2-(\xi\cdot\eta)^2
=|\xi|^2\dist(\eta,\R\xi)^2$ and $|u|^2+|v|^2=\frac12(|\xi|^2+|\eta|^2)$.
Combining these identities gives (ii).
\end{proof}

A trigonometric polynomial such as $F$ does not in general belong to $\HH$.
The following corollary replaces each plane wave by a narrow wave packet
that does, at a cost governed by the spectral mass near its frequency.

\begin{corollary}[Approximating a finite sum of waves]\label{cor:packet}
Let $A>0$, $\ell>A+1$, $q\ge0$, $C_*\ge1$ and $c_*>0$ be fixed. Suppose
that for every sufficiently large $R$ there is a trigonometric polynomial
\[
 U_R(x)=\sum_{j=1}^{J}\big(a_j\cos(\lambda_j\cdot x)+b_j\sin(\lambda_j\cdot x)\big),
\]
with $J\ge1$, real coefficients $a_j,b_j$ and frequencies
$\lambda_j\in\R^d$, all possibly depending on $R$, such that
\begin{gather*}
 \sum_{j=1}^J(|a_j|+|b_j|)\le C_*,\qquad
 \max_j|\lambda_j|\le C_*,\\
 \inf_{\overline B_R}|\nabla U_R|\ge c_*R^{-A},\qquad
 \min_j\mu\big(B(\lambda_j,R^{-\ell})\big)\ge c_*R^{-q}.
\end{gather*}
Then, for every sufficiently large $R$,
\begin{equation}\label{eq:packet}
 I_R\le\frac{C_*^2}{2c_*}+\Psi_R\big(\tfrac{c_*}4R^{-A-q/2}\big).
\end{equation}
\end{corollary}

\begin{proof}
Let $D_j=B(\lambda_j,R^{-\ell})$ and $\phi_j=\one_{D_j}/\mu(D_j)$, a
probability density with respect to $\mu$ with
$\|\phi_j\|_2=\mu(D_j)^{-1/2}\le c_*^{-1/2}R^{q/2}$. Let
\[
 G=\sum_{j=1}^J(a_j+ib_j)\phi_j\in L^2(\mu;\C),\qquad g=G^\herm\in\LL .
\]
By Lemma~\ref{lem:hg}(d) and the triangle inequality,
\begin{equation}\label{eq:packet-norm}
 \|g\|_2\le\|G\|_2\le\sum_j(|a_j|+|b_j|)\,\|\phi_j\|_2
 \le C_*\,c_*^{-1/2}R^{q/2},
\end{equation}
and, since $\re\big[e^{iy}(a-ib)\big]=a\cos y+b\sin y$,
\[
 h_g(x)=\re\int e^{ix\cdot\xi}\,\overline{G(\xi)}\dd\mu(\xi)
 =\sum_{j=1}^J\int\big(a_j\cos(x\cdot\xi)+b_j\sin(x\cdot\xi)\big)\phi_j(\xi)\dd\mu(\xi).
\]
Thus $h_g$ is obtained from $U_R$ by averaging each frequency over the ball
$D_j$. We compare the gradients. For $a,b\in\R$ and $\xi\in\R^d$ put
$\Theta_{a,b}(\xi)=\xi\,\big({-a}\sin(x\cdot\xi)+b\cos(x\cdot\xi)\big)$,
which is the gradient in $x$ of $a\cos(x\cdot\xi)+b\sin(x\cdot\xi)$. For
$\xi\in D_j$ and $|x|\le R$, using that sine and cosine are $1$-Lipschitz,
\[
 |\Theta_{a_j,b_j}(\xi)-\Theta_{a_j,b_j}(\lambda_j)|
 \le|\xi-\lambda_j|(|a_j|+|b_j|)+|\lambda_j|(|a_j|+|b_j|)\,|x|\,|\xi-\lambda_j|
 \le(|a_j|+|b_j|)(1+C_*R)R^{-\ell}.
\]
Differentiating under the integral sign and using $\int\phi_j\dd\mu=1$,
\[
 \sup_{|x|\le R}|\nabla h_g(x)-\nabla U_R(x)|
 \le\sum_j(|a_j|+|b_j|)(1+C_*R)R^{-\ell}\le C_*(1+C_*R)R^{-\ell}.
\]
Since $\ell>A+1$, the right-hand side is at most $\frac{c_*}2R^{-A}$ for
all sufficiently large $R$, and then
$\inf_{\overline B_R}|\nabla h_g|\ge\frac{c_*}2R^{-A}$. Now let
$g'=R^{-q/2}g$. By \eqref{eq:packet-norm}, $\|g'\|_2^2\le C_*^2/c_*$, and
$\inf_{\overline B_R}|\nabla h_{g'}|\ge\frac{c_*}2R^{-A-q/2}$.
Theorem~\ref{th:shift} with $t=\frac{c_*}4R^{-A-q/2}$ gives
\eqref{eq:packet}.
\end{proof}

The scaling by $R^{-q/2}$ in the last step is harmless when controlling the
field to any inverse polynomial precision costs the same power of $R$. The
next section identifies spectra with this property.

\section{Estimating the small-ball term}\label{sec:small}

To use Theorem~\ref{th:rank} one needs a subspace $V\subset\LL$ of small
dimension that approximates the functions
$D^\alpha e_x(\xi)=(i\xi)^\alpha e^{ix\cdot\xi}$, $|x|<R+1$, with an
error that is a large negative power of $R$. Taylor polynomials of the
exponential provide such subspaces. A single expansion suffices when the
spectrum lies in a ball or on a sphere. For a general compact set it pays to
use one expansion on each piece of the spectrum of diameter about $1/R$.

For a compact set $E\subset\R^d$ and $r>0$ let $N(E,r)$ be the least number
of open balls of radius $r$, with arbitrary centers, needed to cover $E$.

\begin{proposition}[Polynomial approximation]\label{prop:small}
Fix $A>0$. In each of the following cases there are constants $C$ and
$R_0$, depending on $A$, $d$ and $\mu$, and in case \textup{(c)} also on
$\varepsilon$, such that the stated bound holds for all $R\ge R_0$.
\begin{itemize}
\item[(a)] If $\supp\mu$ is compact, then
$\Psi_R(R^{-A})\le CR^d\log R$.
\item[(b)] If $\supp\mu\subset S^{d-1}$, then
$\Psi_R(R^{-A})\le CR^{d-1}\log R$.
\item[(c)] With no assumption on the support, for every $\varepsilon>0$,
$\Psi_R(R^{-A})\le CR^{d+\varepsilon}$.
\item[(d)] If $\int e^{b|\xi|^2}\dd\mu(\xi)<\infty$ for some $b>0$, then
$\Psi_R(R^{-A})\le CR^d(\log R)^{1+d/2}$.
\item[(e)] If $E=\supp\mu$ is compact, then
$\Psi_R(R^{-A})\le C\,N(E,R^{-1})\,(\log R)^{d+1}$.
\end{itemize}
Each bound also holds with $c_0R^{-A}$ in place of $R^{-A}$ for any
fixed $c_0>0$, after adjusting the constants.
\end{proposition}

For the assertion about $c_0$, use monotonicity of $\Psi_R$ and
$c_0R^{-A}\ge R^{-A-1}$ for large $R$. We use the following two lemmas
for the polynomial approximation.

\begin{lemma}[Hermitian parts of a complex subspace]\label{lem:hermV}
Let $V_\C\subset L^2(\mu;\C)$ be a complex-linear subspace of finite
dimension $n_\C$, and let $V=\{G^\herm:G\in V_\C\}$, with $G^\herm$ as in
Lemma~\ref{lem:hg}(d). Then $V$ is a real-linear subspace of $\LL$ of
dimension at most $2n_\C$, and for every $e\in\LL$,
\[
 \|(1-P_V)e\|_2\le\inf_{G\in V_\C}\|e-G\|_{L^2(\mu)} .
\]
\end{lemma}

\begin{proof}
The map $G\mapsto G^\herm$ is real-linear, and $V_\C$ has real dimension
$2n_\C$, so its image $V$ is a real-linear subspace of $\LL$ of dimension at
most $2n_\C$. Let $e\in\LL$ and $G\in V_\C$. Since $e^\herm=e$, we have
$e-G^\herm=(e-G)^\herm$, and Lemma~\ref{lem:hg}(d) gives
$\|e-G^\herm\|_2\le\|e-G\|_2$. The left-hand side is at least the distance
$\|(1-P_V)e\|_2$ from $e$ to $V$.
\end{proof}

\begin{lemma}[Polynomials on a frequency ball]\label{lem:poly}
Let $R\ge1$ and $T\ge1$, put $L_0=\lceil e^2(R+1)T\rceil$, and let
\[
 V_\C(T)=\spanop_\C\big\{\xi^\gamma\,\one_{\{|\xi|\le T\}}:|\gamma|\le L_0+k\big\}
 \subset L^2(\mu;\C),\qquad V(T)=\{G^\herm:G\in V_\C(T)\}.
\]
Then $\dim_\R V(T)\le2\dim_\C V_\C(T)\le2(C_dRT)^d$ with $C_d=2d+18$, and
\begin{equation}\label{eq:poly}
 E_R(V(T))^2\le\mu(\R^d)\,T^{2k+2}e^{-14RT}+\tau(T)^2,
 \qquad
 \tau(T)^2:=\int_{\{|\xi|>T\}}|\xi|^{2k+2}\dd\mu(\xi).
\end{equation}
\end{lemma}

\begin{proof}
The number of monomials of degree at most $L$ in $d$ variables is
$\binom{L+d}d\le(L+d)^d$. Here $L=L_0+k$ and
$L_0+k+d\le e^2(R+1)T+1+k+d\le(2e^2+2+2d)RT\le C_dRT$, because $R,T\ge1$
and $k\le d$. Together with Lemma~\ref{lem:hermV} this gives the bound on
the dimensions.

Fix $x\in B_{R+1}$ and $\alpha$ with $1\le|\alpha|\le k+1$, and consider
\[
 G_x(\xi)=\one_{\{|\xi|\le T\}}\,(i\xi)^\alpha\sum_{m=0}^{L_0-1}\frac{(ix\cdot\xi)^m}{m!} .
\]
On the ball $\{|\xi|\le T\}$ this is a polynomial in $\xi$ of degree at
most $|\alpha|+L_0-1\le L_0+k$, so $G_x\in V_\C(T)$. For $|\xi|\le T$ we
have $|x\cdot\xi|\le(R+1)T\le e^{-2}L_0$, and Lemma~\ref{lem:taylor} with
$M+1=L_0$ gives
\[
 |D^\alpha e_x(\xi)-G_x(\xi)|
 \le|\xi^\alpha|\Big(\frac{e\,|x\cdot\xi|}{L_0}\Big)^{L_0}
 \le T^{k+1}e^{-L_0}\le T^{k+1}e^{-7RT}.
\]
For $|\xi|>T$ we have $G_x(\xi)=0$ and
$|D^\alpha e_x(\xi)|=|\xi^\alpha|\le|\xi|^{k+1}$, because $|\xi|>1$.
Integrating the squares against $\mu$,
\[
 \|D^\alpha e_x-G_x\|_2^2\le\mu(\R^d)\,T^{2k+2}e^{-14RT}+\tau(T)^2 .
\]
By Lemma~\ref{lem:hermV} the same bound holds for
$\|(1-P_{V(T)})D^\alpha e_x\|_2^2$. Taking the supremum over $x$ and the
maximum over $\alpha$ gives the bound on $E_R(V(T))$.
\end{proof}

\begin{proof}[Proof of Proposition~\ref{prop:small}]
In each case we choose a subspace $V$ of dimension $n$ and check that
\begin{equation}\label{eq:target}
 R^{d/2}E_R(V)\le c_d\,R^{-A}\qquad\text{for all large }R,
\end{equation}
with $c_d$ as in Theorem~\ref{th:rank}. That theorem then gives
\begin{equation}\label{eq:rank-applied}
 \Psi_R(R^{-A})\le\log2+n\log\big(3+6\sigma_1\sqrt n\,R^A\big).
\end{equation}
In all cases $n$ will be at most a fixed power of $R$, so the logarithm in
\eqref{eq:rank-applied} is at most $C\log R$ for $R\ge2$, and it remains to
bound $n$.

(a) Choose $T\ge1$ with $\supp\mu\subset\{|\xi|\le T\}$ and let $V=V(T)$.
Then $\tau(T)=0$, and \eqref{eq:poly} gives
$E_R(V)\le\mu(\R^d)^{1/2}T^{k+1}e^{-7RT}$. This decays exponentially in
$R$, so \eqref{eq:target} holds. Since $T$ is fixed, $n\le2(C_dRT)^d\le
CR^d$.

(b) Take $T=1$ and $V=V(1)$. As in (a), \eqref{eq:target} holds. We improve
the bound on the dimension. Since $\mu$ is carried by the unit sphere,
$\xi_d^2=1-\xi_1^2-\dots-\xi_{d-1}^2$ for $\mu$-almost every $\xi$.
Substituting this relation repeatedly, every monomial $\xi^\gamma$ with
$|\gamma|\le L$ coincides $\mu$-almost everywhere with a linear combination
of the monomials $\xi_1^{\gamma_1}\cdots\xi_{d-1}^{\gamma_{d-1}}\xi_d^{\epsilon}$
with $\gamma_1+\dots+\gamma_{d-1}\le L$ and $\epsilon\in\{0,1\}$. There are
at most $2\binom{L+d-1}{d-1}\le2(L+d)^{d-1}$ of these. Hence, as a subspace
of $L^2(\mu;\C)$, $V_\C(1)$ has dimension at most $2(C_dR)^{d-1}$, and
$n\le4(C_dR)^{d-1}$.

(c) We may assume $\varepsilon\le1$. Let $T=R^{\varepsilon/(2d)}$ and
$V=V(T)$. Then
$n\le2(C_dR^{1+\varepsilon/(2d)})^d=CR^{d+\varepsilon/2}$. Choose an integer
$M$ with $M\varepsilon/(2d)\ge A+d/2+1$. By Lemma~\ref{lem:moments},
\[
 \tau(T)^2\le T^{-2M}\int|\xi|^{2k+2+2M}\dd\mu(\xi)\le C_MR^{-2A-d-2}.
\]
In \eqref{eq:poly} the first term of the bound on $E_R(V)^2$ is at most
$\mu(\R^d)R^{2k+2}e^{-14R}$. It follows that
$R^{d/2}E_R(V)\le CR^{-A-1}$, so \eqref{eq:target} holds. Finally, by
\eqref{eq:rank-applied},
\[
 \Psi_R(R^{-A})\le\log 2+CR^{d+\varepsilon/2}\log R\le CR^{d+\varepsilon}.
\]

(d) Let $\vartheta=(2A+d+3)/b$, $T=(\vartheta\log R)^{1/2}$ and $V=V(T)$.
The function $r\mapsto r^{2k+2}e^{-br^2}$ is decreasing for
$r^2\ge(k+1)/b$. For $R$ so large that $T^2\ge(k+1)/b$ and $T\ge1$,
\[
 \tau(T)^2\le T^{2k+2}e^{-bT^2}\int e^{b|\xi|^2}\dd\mu(\xi)
 =C(\vartheta\log R)^{k+1}R^{-2A-d-3} .
\]
The first term of the bound on $E_R(V)^2$ in \eqref{eq:poly} is at most
$\mu(\R^d)T^{2k+2}e^{-14R}$. Hence \eqref{eq:target} holds. Moreover
$n\le2(C_dRT)^d\le CR^d(\log R)^{d/2}$, and \eqref{eq:rank-applied} gives
the bound $CR^d(\log R)^{1+d/2}$.

(e) Let $N=N(E,R^{-1})$ and cover $E$ by balls $B(\zeta_i,R^{-1})$,
$1\le i\le N$. The sets
$E_i=\big(E\cap B(\zeta_i,R^{-1})\big)\setminus\bigcup_{l<i}B(\zeta_l,R^{-1})$
are Borel, pairwise disjoint, and their union is $E$. Let
$T_E=\max\{1,\sup_{\xi\in E}|\xi|\}$ and let
\begin{gather*}
 L_1=\lceil(A+d+1)\log R\rceil+15,\\
 V_\C=\spanop_\C\big\{\xi^\gamma\,\one_{E_i}:|\gamma|\le L_1+k,\ 1\le i\le N\big\},
 \qquad V=\{G^\herm:G\in V_\C\}.
\end{gather*}
By Lemma~\ref{lem:hermV}, $n=\dim_\R V\le2N(L_1+k+d)^d\le CN(\log R)^d$ for
$R\ge2$. Since $E$ is bounded, $N\le CR^d$, so $n$ is at most a fixed power of $R$.

Fix $x\in B_{R+1}$ and $\alpha$ with $1\le|\alpha|\le k+1$. On $E_i$ write
$e^{ix\cdot\xi}=e^{ix\cdot\zeta_i}e^{ix\cdot(\xi-\zeta_i)}$ and expand the
second factor:
\[
 G_x(\xi)=\sum_{i=1}^N\one_{E_i}(\xi)\,(i\xi)^\alpha\,e^{ix\cdot\zeta_i}
 \sum_{m=0}^{L_1-1}\frac{\big(ix\cdot(\xi-\zeta_i)\big)^m}{m!} .
\]
On each $E_i$ this is a polynomial in $\xi$ of degree at most $L_1+k$, so
$G_x\in V_\C$. For $\xi\in E_i$ and $R\ge1$ we have
$|x\cdot(\xi-\zeta_i)|\le(R+1)/R\le2$. By Lemma~\ref{lem:taylor} with
$M+1=L_1$, and since $L_1\ge2e^2$,
\[
 |D^\alpha e_x(\xi)-G_x(\xi)|\le T_E^{k+1}\Big(\frac{2e}{L_1}\Big)^{L_1}
 \le T_E^{k+1}e^{-L_1}\le T_E^{k+1}R^{-A-d-1}\qquad(\xi\in E).
\]
By Lemma~\ref{lem:hermV},
$E_R(V)\le\mu(\R^d)^{1/2}T_E^{k+1}R^{-A-d-1}$, so \eqref{eq:target} holds.
Now \eqref{eq:rank-applied} gives
$\Psi_R(R^{-A})\le\log2+CN(\log R)^d\cdot C\log R$, which is the claim
because $N\ge1$.
\end{proof}

\section{Ahlfors regular spectra}\label{sec:ahlfors}

We first state the covering and annular mass estimates that follow from
regularity. They control the small-ball cost and the two constructions of
a deterministic shift in Theorem~\ref{thm:ahlfors}.

\subsection{Consequences of regularity}

\begin{lemma}\label{lem:reg}
Let $\mu$ be an $s$-Ahlfors regular measure on $\R^d$ with compact support
$E$ and constants $c,C,r_0$ as in \eqref{eq:ahlfors}.
\begin{itemize}
\item[(a)] For every $\eta\in\R^d$ and $0<r\le r_0/2$,
$\mu(B(\eta,r))\le2^sC\,r^s$.
\item[(b)] For $0<r\le r_0$, $N(E,r)\le2^sc^{-1}\mu(\R^d)\,r^{-s}$.
\item[(c)] Let $\Tilde{\kappa}=(c/(2C))^{1/s}$. For every $\xi\in E$ and
$0<r\le r_0$ we have $\mu\big(B(\xi,r)\setminus B(\xi, \Tilde{\kappa} r)\big)\ge\frac c2r^s$,
and there is $\eta\in E$ with $\Tilde{\kappa} r\le|\xi-\eta|<r$.
\end{itemize}
\end{lemma}

\begin{proof}
(a) If $B(\eta,r)$ does not meet $E$ its measure is zero. Otherwise choose
$\xi\in E\cap B(\eta,r)$. Then $B(\eta,r)\subset B(\xi,2r)$ and
$2r\le r_0$, so $\mu(B(\eta,r))\le C(2r)^s$.

(b) Let $\xi_1,\dots,\xi_n$ be a maximal subset of $E$ with mutual distances
at least $r$. The balls $B(\xi_i,r/2)$ are disjoint, and each has measure
at least $c(r/2)^s$. Hence $n\,c\,(r/2)^s\le\mu(\R^d)$. By maximality the
balls $B(\xi_i,r)$ cover $E$, so $N(E,r)\le n$.

(c) By \eqref{eq:ahlfors},
$\mu(B(\xi,r)\setminus B(\xi,\Tilde{\kappa} r))\ge cr^s-C\Tilde{\kappa}^sr^s=\frac c2r^s$.
A Borel set of positive measure meets the support of $\mu$, which gives
$\eta$.
\end{proof}

\subsection{Proof of Theorem~\ref{thm:ahlfors}}

Let $c,C,r_0$ be the constants of \eqref{eq:ahlfors}, and put
\[
 T_E=\max\Big\{1,\ \sup_{\xi\in E}|\xi|\Big\}.
\]
\emph{Lower bound on $I_R$.} On $E$ the weight in \eqref{eq:mass} is at most
$T_E^2(1+T_E^2)^k$. By Lemma~\ref{lem:reg}(a), for $R\ge2/r_0$,
\[
 m_R\le T_E^2(1+T_E^2)^k\sup_\eta\mu\big(B(\eta,R^{-1})\big)\le C'R^{-s},
\]
and Theorem~\ref{th:upper} gives $I_R\ge cR^s$ for large $R$.

\emph{The small-ball term.} By Lemma~\ref{lem:reg}(b),
$N(E,R^{-1})\le C'R^s$ for $R\ge1/r_0$. Proposition~\ref{prop:small}(e) shows that for all fixed $A>0$ and $c_0>0$,
\begin{equation}\label{eq:ahlfors-small}
 \Psi_R(c_0R^{-A})\le C_{A,c_0}R^s(\log R)^{d+1}
 \qquad\text{for all large }R .
\end{equation}
In view of Theorem~\ref{th:shift}, it remains to find, for all large $R$, a
function $g\in\LL$ of bounded norm such that
$\inf_{\overline B_R}|\nabla h_g|$ is at least a fixed inverse power of
$R$.

\emph{Case \textup{(A)}: the origin belongs to $E$.} Let $R\ge1/r_0$ and
$r=1/R$. By Lemma~\ref{lem:reg}(c) with $\xi=0$, the annulus
$\{\Tilde{\kappa} r\le|\xi|<r\}$ has measure at least $\frac c2r^s$, so
\[
 \sum_{j=1}^d\int_{\{|\xi|\le r\}}\xi_j^2\dd\mu(\xi)
 =\int_{\{|\xi|\le r\}}|\xi|^2\dd\mu(\xi)\ge(\Tilde{\kappa} r)^2\,\frac c2\,r^s .
\]
Hence there is a coordinate direction $e_j$ such that, in the notation of
Proposition~\ref{prop:slope} with $\delta=1$,
\[
 v_R(e_j)\ge c'R^{-(s+2)},\qquad c'=\frac{c\,\Tilde{\kappa}^2}{2d} .
\]
Apply Proposition~\ref{prop:slope}(a) with $u=e_j$ and $b=R^{-(s+2)/2}$. It
gives $g\in\LL$ with $\|g\|_2^2=b^2/v_R(e_j)\le1/c'$ and
$\inf_{\overline B_R}|\nabla h_g|\ge b\cos1$. By Theorem~\ref{th:shift} with
$t=\frac12(\cos1)R^{-(s+2)/2}$ and by \eqref{eq:ahlfors-small},
\[
 I_R\le\frac1{2c'}+\Psi_R\big(\tfrac12(\cos1)R^{-(s+2)/2}\big)
 \le CR^s(\log R)^{d+1}.
\]

\emph{Case \textup{(B)}: transverse pairs.} For large $R$ we may apply
\eqref{eq:transverse-pair} with $r=1/(2R)$. This gives $\xi,\eta\in E$ with
\[
 |\xi|\ge a_0,\qquad|\xi-\eta|\le\frac1{2R},\qquad
 \dist(\eta,\R\xi)\ge\frac{b_0}{2R} .
\]
Let $U_R$ be the function $F$ of Lemma~\ref{lem:twowave} for this pair.
Since $|\xi|^2+|\eta|^2\le2T_E^2$, part (ii) of that lemma gives
\[
 \inf_{\overline B_R}|\nabla U_R|\ge\frac12\cdot
 \frac{a_0\,b_0/(2R)}{\sqrt2\cdot\sqrt2\,T_E}=\frac{a_0b_0}{8T_E}\,R^{-1}.
\]
By \eqref{eq:twowave}, $U_R$ is a trigonometric polynomial with the two
frequencies $\xi,\eta\in E$, of norm at most $T_E$, and the sum of the
absolute values of its sine and cosine coefficients is $\sqrt2$.
By \eqref{eq:ahlfors},
$\mu(B(\xi,R^{-3}))$ and $\mu(B(\eta,R^{-3}))$ are at least $cR^{-3s}$ once
$R^{-3}\le r_0$. Corollary~\ref{cor:packet} applies with $A=1$, $\ell=3$
and $q=3s$, and together with \eqref{eq:ahlfors-small} it gives
\[
 I_R\le C+\Psi_R\big(\tfrac{c_*}4R^{-1-3s/2}\big)\le CR^s(\log R)^{d+1}.
\]

Both constructions give $I_R\le C+\Psi_R(c_0R^{-A})$ for constants
$c_0,A>0$. If $s=d$, Proposition~\ref{prop:small}(a) bounds this by
$CR^s\log R$. If $s=d-1$ and $E\subset S^{d-1}$, part~(b) gives the same
improvement.

\emph{Condition \textup{(B)} holds when $s>1$.} Since $E$ spans $\R^d$, we
can fix $\xi\in E$ with $\xi\ne0$. Let $0<\theta\le1/4$, to be chosen, let
$0<r\le r_0$, and consider the part of the ball $B(\xi,r)$ that is close to
the line $\R\xi$,
\[
 \mathcal T=\{\eta\in B(\xi,r):\dist(\eta,\R\xi)<\theta r\}.
\]
For $\eta\in\mathcal T$ let $\pi(\eta)$ be its orthogonal projection onto
the line $\R\xi$. Since $\pi$ does not increase distances and
$\pi(\xi)=\xi$, the point $\pi(\eta)$ lies on the segment of length $2r$
centered at $\xi$ on that line. Choose $\lceil1/\theta\rceil\le2/\theta$
points $y_i$ on this segment such that every point of the segment is within
distance $\theta r$ of one of them. Then
$|\eta-y_i|\le|\eta-\pi(\eta)|+|\pi(\eta)-y_i|<2\theta r$ for a suitable
$i$. Thus $\mathcal T$ is covered by at most $2/\theta$ balls of radius
$2\theta r\le r_0/2$, and by Lemma~\ref{lem:reg}(a),
\[
 \mu(\mathcal T)\le\frac2\theta\cdot2^sC(2\theta r)^s
 =2\cdot4^sC\,\theta^{s-1}r^s .
\]
Because $s>1$ we can choose $\theta$ so small that
$2\cdot4^sC\theta^{s-1}<c$. Then
$\mu(\mathcal T)<cr^s\le\mu(B(\xi,r))$, so $B(\xi,r)\setminus\mathcal T$
has positive measure and contains a point $\eta\in E$. This point satisfies
$|\xi-\eta|<r$ and $\dist(\eta,\R\xi)\ge\theta r$. Hence
\eqref{eq:transverse-pair} holds with $a_0=|\xi|$ and $b_0=\theta$.

\emph{Condition \textup{(B)} holds when $E$ lies on a centered sphere.}
Suppose $|\xi|=\varrho>0$ for all $\xi\in E$. Fix $\xi\in E$ and let
$0<r\le\min\{r_0,\varrho\}$. By Lemma~\ref{lem:reg}(c) there is $\eta\in E$
with $\Tilde{\kappa} r\le|\xi-\eta|<r$. Since $|\xi|=|\eta|$,
\[
 \xi\cdot(\eta-\xi)=\xi\cdot\eta-|\xi|^2=-\tfrac12|\eta-\xi|^2 .
\]
Therefore the component of $\eta-\xi$ along $\xi$ has length
$|\eta-\xi|^2/(2\varrho)\le|\eta-\xi|/2$, and the component orthogonal to
$\xi$ has length at least $\frac{\sqrt3}2|\eta-\xi|$. The latter equals
$\dist(\eta,\R\xi)$. Thus $\dist(\eta,\R\xi)\ge\frac{\sqrt3}2\Tilde{\kappa} r$, and
\eqref{eq:transverse-pair} holds with $a_0=\varrho$ and
$b_0=\frac{\sqrt3}2\Tilde{\kappa}$. \qed

\section{Spectral densities near the origin}\label{sec:origin}

\begin{proof}[Proof of Theorem~\ref{thm:origin}]
Write $w$ for the spectral density, $r_0$ for the radius of the power-law
comparison, and $a=d+2-\beta$. Since $w$ is positive almost everywhere
on $B(0,r_0)$, the spectrum spans $\R^d$.

\emph{Local spectral mass.}
The density of $\nu$ in \eqref{eq:mass} is comparable to
$|\xi|^{2-\beta}$ on $B(0,r_0)$ and bounded outside it. For $\beta\le2$
this gives $m_R\le CR^{-d}$. Fix $\eta$ with $|\eta|=3r_0/4$.
For large $R$ the density of $\nu$ is bounded below on
$B(\eta,1/R)$, giving $m_R\ge cR^{-d}$.
For $\beta>2$, radial monotonicity gives
\[
 \int_{B(\eta,r)}|\xi|^{2-\beta}\dd\xi
 \le \int_{B(0,r)}|\xi|^{2-\beta}\dd\xi
 = \frac{|S^{d-1}|}{a}\,r^a .
\]
Indeed, the parts of the two balls outside their intersection have equal
volume, and the integrand is larger on the part closer to the origin.
Thus $m_R\le C(R^{-a}+R^{-d})$ in this regime, and the ball centered at
zero supplies the matching lower bound. In all cases
$m_R\asymp R^{-\min\{d,a\}}$, so Theorem~\ref{th:upper} gives the
lower bound on $I_R$.

\emph{The low-frequency slope.}
Take $\delta=1$ and $u=e_1$ in Proposition~\ref{prop:slope}.
For $R>1/r_0$, comparison with the power law and integration in polar
coordinates give
\[
 v_R(e_1)=\int_{|\xi|\le 1/R}\xi_1^2 w(\xi)\dd\xi
 \asymp \int_{|\xi|\le 1/R}\xi_1^2|\xi|^{-\beta}\dd\xi
 =\frac{|S^{d-1}|}{da}\,R^{-a}.
\]
If $\beta=2$, the second bound in \eqref{eq:slopebounds} gives
$I_R\le C(R^a+R^d)=CR^d$. If $2<\beta<d$, the first bound gives
$I_R\le CR^a\log R$.

For $0\le\beta<2$, use Proposition~\ref{prop:slope}(a) with
$b=2R^{-1}/\cos 1$. The resulting shift has gradient at least $2/R$
and squared norm $b^2/v_R(e_1)\le CR^{d-\beta}$. Consequently
\[
 I_R\le CR^{d-\beta}+\Psi_R(R^{-1})
\]
by Theorem~\ref{th:shift}. Proposition~\ref{prop:small}(c) bounds the
right-hand side by $C_\varepsilon R^{d+\varepsilon}$ for each
$\varepsilon>0$. With compact support, part~(a) gives $CR^d\log R$.
Under the Gaussian moment condition, part~(d) gives
$CR^d(\log R)^{1+d/2}$.
\end{proof}

\subsection{Planar radially monotone densities}

\begin{proof}[Proof of Proposition~\ref{prop:planar}]
The measure $\mu$ is finite, symmetric and compactly supported, and $w>0$
on some interval $(0,r_1)$, so $\supp\mu$ contains a disc and spans $\R^2$.
Since $w$ is nonincreasing, for every $r>0$,
\[
 \pi r^2w(r)\le\int_{\{|\xi|\le r\}}w(|\xi|)\dd\xi\le\mu(\R^2).
\]
Thus $|\xi|^2w(|\xi|)$ is bounded. As $\mu$ has compact support, $\nu$ has
a bounded density, $m_R\le CR^{-2}$, and Theorem~\ref{th:upper} gives
$I_R\ge cR^2$.

For the upper bound, $w$ is bounded below by a positive constant on a
smaller disc about the origin. Thus $v_R(e_1)\ge cR^{-4}$ for large $R$.
Taking $b=2R^{-1}/\cos 1$ in Proposition~\ref{prop:slope}(a) gives a shift of
squared norm at most $CR^2$ with gradient at least $2/R$ on $\overline B_R$.
Theorem~\ref{th:shift} and Proposition~\ref{prop:small}(a) give
$I_R\le CR^2+\Psi_R(R^{-1})\le CR^2\log R$.
\end{proof}

\subsection{Integrable covariances}\label{sec:density}

\begin{proof}[Proof of Proposition~\ref{prop:short-range}]
Since $K \in L^1(\R^d)$, Fourier inversion gives a bounded,
continuous spectral density $w=(2\pi)^{-d}\widehat K$. It is nonnegative
and positive on some ball $B(\zeta,r_0)$ with $\zeta\ne0$, where, after
shrinking $r_0$, we have $w\ge c_1>0$. In particular the support spans
$\R^d$. Write $W_k(\xi)=|\xi|^2(1+|\xi|^2)^k$. For $1<q<\infty$ and
every ball $D$ of radius $1/R$, H\"older's inequality gives
\[
 \nu(D)\le \Big(\int W_k^q\dd\mu\Big)^{1/q}\mu(D)^{1-1/q}
 \le C_q R^{-d(1-1/q)} .
\]
The integral is finite by Lemma~\ref{lem:moments}. Theorem~\ref{th:upper}
therefore gives $\liminf_{R\to\infty}\log I_R/\log R\ge d$ by letting
$q\to\infty$. When $W_kw$ is bounded, the same theorem gives
$I_R\ge cR^d$ directly.

For the converse, choose a unit vector $\Tilde{u} \perp\zeta$ and take
$\xi,\eta=\zeta\pm \Tilde{u}/(4R)$. Lemma~\ref{lem:twowave} gives a sum of two
waves with bounded coefficients and gradient at least $1/(8R)$ throughout
$\overline B_R$. For large $R$ the balls of radius $R^{-3}$ about both
frequencies lie in $B(\zeta,r_0)$, so each has mass at least
$c_1|B_1|R^{-3d}$. Corollary~\ref{cor:packet} and
Proposition~\ref{prop:small}(c) now give, for every $\varepsilon>0$,
\[
 I_R\le C+\Psi_R(cR^{-1-3d/2})\le C_\varepsilon R^{d+\varepsilon}.
 \qedhere
\]
\end{proof}

\end{document}